\documentclass[12pt]{amsart}

\usepackage{amsmath,amsthm,amssymb,amsfonts,mathrsfs}
\usepackage{xcolor}
\usepackage[colorlinks,citecolor=black,linkcolor=black,hypertexnames=false]{hyperref}
\allowdisplaybreaks

\newcommand{\supp}{\operatorname{supp}}
\renewcommand{\L}{\mathcal L}
\newcommand{\Pp}{\mathcal P}
\newcommand{\N}{\mathcal N}
\newtheorem{thm}{Theorem}[section]
\newtheorem{prop}[thm]{Proposition}
\newtheorem{cor}[thm]{Corollary}
\newtheorem{lem}[thm]{Lemma}
\theoremstyle{definition}
\newtheorem{defn}[thm]{Definition}
\newtheorem{rem}[thm]{Remark}
\numberwithin{equation}{section}

\title[The Neumann problem for Schr\"odinger operators]
{The Neumann problem for Schr\"odinger operators on Dirichlet metric spaces}

\author[C. Zhang]{Chao Zhang}
\thanks{  This work was supported  by the National Natural Science Foundation of China (Grant No.  11971431) and the Natural Science Foundation of Zhejiang Province (Grant No. LY22A010011)}

\hypersetup{
  pdftitle={The Neumann problem for Schrodinger operators on Dirichlet metric spaces},
  pdfsubject={Neumann problems for Schrodinger operators on Dirichlet metric spaces},
  pdfkeywords={Schrodinger operator, Neumann problem, Poisson semigroup, Hardy space, Dirichlet metric space}
}

\address{Department of Mathematics, Zhejiang University of Science and Technology,
Hangzhou 310023, PR China}
\email{zaoyangzhangchao@163.com}

\makeatletter
\@namedef{subjclassname@2020}{\textup{2020} Mathematics Subject Classification}
\makeatother

\begin{document}

\begin{abstract}
Let $(X,d,\mu,\mathscr E)$ be a strongly regular complete Dirichlet
metric space satisfying doubling and the carr\'e du champ $(P_2)$
inequality.  For $\L=L+V$, where  $L$ is the nonnegative self-adjoint operator associated with
$\mathscr E$,
$0\not\equiv V\in RH_q(X)\cap A_\infty(X)$ and
$q\ge (Q+1)/2$, we prove Whitney-averaged full-gradient regularity for the
Neumann problem with $L^p$ data, $1<p\le2$, and with data in the
operator-adapted Hardy space $H_\L^p(X)$ for every $0<p\le1$.  The solution
is constructed by the Poisson semigroup and is unique in a normalized
regularity class.
\end{abstract}

\maketitle

\section{Introduction}
\enlargethispage{2pt}

Boundary value problems for elliptic operators connect partial
differential equations, harmonic analysis, and semigroup theory.  In this
paper, we study the Neumann problem for Schr\"odinger operators with reverse
H\"older potentials on general Dirichlet metric spaces.  We establish
well-posedness and regularity estimates for boundary data in both Lebesgue
spaces and operator-adapted Hardy spaces.

\subsection{Setting and notation}
\enlargethispage{\baselineskip}

We first describe the framework used throughout the paper.  Let
$(X,d,\mu)$ be a complete, locally compact, separable, and connected metric
measure space.  Assume that $\mu$ is finite on compact sets and positive on
nonempty open sets.  Let $\mathscr E$ be a strongly local, regular Dirichlet
form on $L^2(X,\mu)$ that admits a carr\'e du champ.  We assume that the
intrinsic distance of $\mathscr E$ is finite, induces the topology of $X$,
and is quantitatively comparable with $d$.  We refer to
$(X,d,\mu,\mathscr E)$ as a strongly regular Dirichlet metric space and
denote by $L$ the nonnegative self-adjoint operator associated with
$\mathscr E$.  We also use the standard $L^2$ cotangent module
$L^2(T^*X)$ and its closed linear differential
\[
 \mathbf d:\mathcal D(\mathscr E)\longrightarrow L^2(T^*X),
 \qquad |\mathbf df|_{T^*X}^2=\frac{d\Gamma(f,f)}{d\mu}.
\]
Here $\mathcal D(\mathscr E)$ is the form domain, equipped with the
Hilbert norm
\[
 \|f\|_{\mathcal D(\mathscr E)}
 :=\bigl(\|f\|_{L^2(X)}^2+\mathscr E(f,f)\bigr)^{1/2}.
\]
The cotangent module $L^2(T^*X)$ can be realized as the completion of
finite simple one-forms $\sum_j\mathbf1_{A_j}\mathbf df_j$, where each
$A_j$ is measurable and $f_j\in\mathcal D(\mathscr E)$.  Its pointwise
inner product is determined by
$\langle\mathbf df,\mathbf dg\rangle_{T^*X}
=d\Gamma(f,g)/d\mu$.  In particular,
\[
 \|\mathbf df\|_{L^2(T^*X)}^2
 =\int_X|\mathbf df|_{T^*X}^2\,d\mu
 =\mathscr E(f,f).
\]
We use $L^2(X;T^*X)$ and $L^2(T^*X)$ interchangeably.

When vector-valued linearity matters, $\nabla_xf$ denotes
$\mathbf df$; in scalar inequalities, it denotes the pointwise module
norm $|\mathbf df|_{T^*X}$.   For a ball $B=B(x,r)$, we write $r_B=r$ and
$f_B=\mu(B)^{-1}\int_B f\,d\mu$.

We impose the doubling condition
\begin{equation}\tag{$D$}\label{eq:doubling}
\mu(B(x, 2 r)) \leq C_{D} \mu(B(x, r)),
\end{equation}
and fix an exponent $Q>1$ for which
\[
\mu(B(x,R)) \leq C\left(\frac{R}{r}\right)^{Q}\mu(B(x,r)),
\qquad 0<r \leq R.
\]
We also assume the scale-invariant $L^2$ Poincar\'e inequality
\begin{equation}\tag{$P_2$}\label{P2}
\left(\frac{1}{\mu(B)} \int_{B}\left|f-f_{B}\right|^{2}\,d\mu\right)^{1/2}
\leq C r_{B}\left(\frac{1}{\mu(B)}
\int_{B}\left|\nabla_{x} f\right|^{2}\,d\mu\right)^{1/2}.
\end{equation}
Here and below, \eqref{P2} is understood for functions in the local
form domain.  Together with the compatibility of the two metrics,
\eqref{eq:doubling} and \eqref{P2} imply the Gaussian and
Davies--Gaffney estimates used later.

The Schr\"odinger operator studied in this paper is
\[
\mathcal{L}=L+V, \quad 0\not\equiv V \in RH_{q}(X)\cap A_\infty(X), \quad q \geq \frac{Q+1}{2},
\]
where, for $1<q<\infty$, the condition $V\in RH_q(X)$ means that
\[
\left(\frac{1}{\mu(B)}\int_B V^q\,d\mu\right)^{1/q}
\leq \frac{C_{RH}}{\mu(B)}\int_B V\,d\mu
\]
for every ball $B$.  The $A_\infty$ condition is an independent
standing assumption. It is not inferred from the displayed $RH_q$
hypothesis.  In particular, $V\in A_\infty$ implies that $V$ is positive
almost everywhere and that the measure $V\,d\mu$ is doubling.  Unless
stated otherwise, constants may depend on the doubling and Poincar\'e data,
the metric--form comparability, the reverse H\"older and $A_\infty$
characteristics, $Q$, and the fixed aperture $\kappa$.  Dependence on $p$
and $\sigma$ is indicated when relevant.

The Schr\"odinger form associated with $\mathcal L$ is
\[
 \mathscr E_V(f,h):=\mathscr E(f,h)+\int_XVf\overline h\,d\mu,
 \qquad
 {\mathcal D(\mathscr E_V)}
 :=\left\{f\in{\mathcal D(\mathscr E)}:
          \int_XV|f|^2\,d\mu<\infty\right\}.
\]
This is a closed form, and $\mathcal L$ is a
nonnegative self-adjoint operator.  Its Poisson semigroup is
\[
\mathcal{P}_{t}=e^{-t \sqrt{\mathcal{L}}}
\]
and its critical-radius function is defined by
\[
\rho(x)=\sup \left\{r>0:
\frac{r^{2}}{\mu(B(x,r))}\int_{B(x,r)}V\,d\mu \leq 1\right\}.
\]
Standard critical-radius estimates give
$0<\rho(x)<\infty$ for every $x\in X$.

\begin{rem}\label{rem:assumption-roles}
The assumptions above play distinct roles.  Regularity and strong
locality of $\mathscr E$, compatibility of its intrinsic metric with $d$,
doubling, and $(P_2)$ provide cutoffs, Gaussian bounds, product Poincar\'e
inequalities, and the cotangent-module differential.  The nonnegativity
and nontriviality of $V$, together with $V\in RH_q\cap A_\infty$, provide
the critical radius, the Fefferman--Phong inequality, and a
potential-compatible weighted mean.  The threshold $q\ge(Q+1)/2$ enters
the Sobolev comparison in Lemma~\ref{lem:Cotlar-Whitney}.  The stronger
condition \eqref{q-weighted} is only a sufficient hypothesis for the
optional weighted $L^2$ estimate and is not claimed to be sharp.  Some
assumptions on the potential may be relaxable, but this would require new
proofs of the critical-radius and weighted-mean estimates.  We deliberately
exclude $V\equiv0$ and discuss this case after the main theorems.
\end{rem}
For the Laplacian on the upper half-space, the Poisson semigroup
encodes both the Dirichlet and Neumann problems, whose regularity theory is
classical.  A nonnegative potential $V$ changes this picture in two
essential ways.  First, the associated semigroup need not preserve
constants.  Second, local estimates are no longer governed by a homogeneous
scale; their natural scale is the spatially varying critical radius
$\rho(x)$.  For the Laplacian on bounded Lipschitz domains, Dahlberg and
Kenig \cite{DahlbergKenig} established the foundational Hardy-space and
$L^p$ theory for the Neumann problem.  Their theorem treats the zero-potential problem on general Lipschitz domains
by layer-potential methods, whereas we consider a product extension over an
abstract metric space and assume a nonzero reverse H\"older potential.
Our result should therefore be viewed as a product-space analogue in a
different direction, rather than as a direct extension of
\cite{DahlbergKenig}.

In Euclidean space, Shen developed estimates for Schr\"odinger
operators with reverse H\"older potentials \cite{Shen} and studied the
Neumann problem on Lipschitz domains \cite{ShenNeumann}; see also Tao and
Wang \cite{TaoWang}.  Song and Yan obtained weighted Hardy-space estimates
for the associated Riesz transforms \cite{SongYan}.  The square-root
formula for the Neumann solution belongs to the classical
functional-calculus framework; see Auscher and Tchamitchian
\cite{AuscherTchamitchian}.  More recently, Morris and Turner
\cite{MorrisTurner} considered square-integrable boundary data for
nonsmooth singular Schr\"odinger equations, and Dumont and Morris
\cite{DumontMorris} {(version 2, including its Neumann results)} developed boundary-value and operator-adapted
Hardy-space results for singular Schr\"odinger equations with block
structure.  These results are Euclidean and rely on first-order functional
calculus or coefficient structures different from the Dirichlet-metric
framework considered here.

The coordinate-free Dirichlet-form framework includes Riemannian
manifolds, weighted measure spaces, and many other non-Euclidean examples;
see Fukushima, Oshima and Takeda \cite{FukushimaOshimaTakeda} for the
foundations.  Under doubling and the scale-invariant carr\'e du champ
$L^2$ Poincar\'e inequality, the required second-order semigroup theory,
including off-diagonal and energy estimates, is well established.  No
additional open Poincar\'e assumption is needed.  Indeed, the
intrinsic-metric equivalence of Koskela and Zhou
\cite[Proposition~2.1]{KoskelaZhou}, combined with the Keith--Zhong
open-endedness theorem \cite{KeithZhong}, shows that
\eqref{eq:doubling} and \eqref{P2} imply a carr\'e du champ $(P_r)$
inequality for every $r<2$ sufficiently close to $2$; see
Lemma~\ref{lem:derived-open-Poincare}.  The spatial Riesz transform is then
bounded on $L^p$ for $1<p\le2$.  By contrast, boundedness for $p>2$
generally requires additional geometric regularity
\cite{ACDH,CoulhonDuong}.  This asymmetry determines the exponent range in
our Neumann theorem.

Fix $0<\kappa<1/4$.  For a measurable field $F$ on
$X\times\mathbb R_+$, define the Whitney-averaged non-tangential maximal
function by
\begin{equation}\label{N2-def}
\mathcal{N}_{2} F(x)=
\operatorname*{ess\,sup}_{\substack{(y,t)\in X\times\mathbb R_+\\
d(x,y)<\kappa t}}
\left(\frac{1}{t\mu(B(y,\kappa t))}
\int_{(1-\kappa)t}^{(1+\kappa)t}
\int_{B(y,\kappa t)}|F(z,s)|^{2}\,d\mu(z)\,ds\right)^{1/2}.
\end{equation}
The volume normalization in \eqref{N2-def}, rather than a power
$t^{-Q}$, is the natural choice under the doubling assumption.
When $X=\mathbb R^n$, the functional in \eqref{N2-def} agrees with
Huang's $\mathcal N(\mathcal W_2F)$ up to fixed changes in the cone aperture
and Whitney-box parameters.  Consequently,
$\|\mathcal N_2F\|_{L^p}$ is the $T_\infty^{p,2}$ quasi-norm in the
notation of \cite[Definition~1.1 and Observation~2.4]{Huang}.  Our notation
$T_2^{p,\infty}$ places the Whitney exponent $2$ in the subscript and the
outer supremum exponent $\infty$ in the superscript, so the indices appear
in the opposite order.  Because Huang's results concern the Euclidean
upper half-space, separate arguments are needed in the present
Dirichlet-metric setting.

For $0<p<\infty$ and $0\leq\sigma\leq1$, we measure regularity by
the following functional, which is a norm for $p\ge1$ and a quasi-norm for
$p<1$:
\begin{align*}
\|u\|_{\mathfrak{N}_{\sigma}^{p}}:= {}&
\left\|\mathcal{N}_{2}\left(\nabla_{x,t}u\right)\right\|_{L^{p}(X)}
 +\left(\int_{0}^{\infty}\int_{X}
 \left|V(x)^{\sigma}\rho(x)^{2\sigma-1}u(x,t)\right|^{p}
 \frac{d\mu(x)\,dt}{\rho(x)}\right)^{1/p}.
\end{align*}
Here and below, $V^0$ denotes the constant function $1$, including
on the null set of $V$.  Equivalently, the second term is
\[
\left(\int_{0}^{\infty}\int_{X}|u(x,t)|^{p}V(x)^{\sigma p}
\rho(x)^{2\sigma p-p-1}\,d\mu(x)\,dt\right)^{1/p}.
\]

We also use the unweighted regularity functional, which is a seminorm
for $p\ge1$ and a quasi-seminorm for $p<1$:
\begin{equation*}
\|u\|_{\mathfrak{R}^{p}}:=
\left\|\mathcal{N}_{2}\left(\nabla_{x,t}u\right)\right\|_{L^{p}(X)}.
\end{equation*}

All statements about slices at each $t>0$ use the local
$L^2$-continuous time representative. Local time difference quotients
and cutoff energy estimates also give this representative for
$\partial_tu$ on interior cylinders; the detailed argument is in
Proposition~\ref{prop:representation} and
Lemma~\ref{lem:Dirichlet-general}. Boundary traces mean the limits
specified after the two main theorems.

We call $u$ a local weak solution of
$\partial_{tt}u-\mathcal L u=0$ if
\[
u,\ \partial_tu,\ \nabla_xu,\ V^{1/2}u\in L_{\mathrm{loc}}^2,
\]
and if
\[
\int_{\mathbb{R}_{+}} \int_{X}\left(\partial_{t} u\,
\overline{\partial_{t} \varphi}
+\frac{d\Gamma(u,\overline\varphi)}{d\mu}
+V u\overline\varphi\right) d \mu d t=0
\]
for every compactly supported test function $\varphi$ in the product
form domain.  The form, carr\'e du champ, and differential are complexified
sesquilinearly, so the energy arguments below take real parts after
testing.  We denote by $\mathfrak R^p$ the class of local weak solutions
with finite unweighted regularity seminorm, and by
$\mathfrak N_\sigma^p$ the corresponding class defined by the full norm.

We say that $g$ is spectrally localized if
$g=\mathbf1_{[a,b]}(\mathcal L)f$ for some $f\in L^2(X)$ and
$0<a<b<\infty$.  The boundary of the upper half-space is $X\times\{0\}$,
and the outward normal derivative is $-\partial_t$.  Because the vertical
coefficient in the product form is the identity, this is also the conormal
derivative.  We therefore use the term ``normal derivative'' throughout
and write the Neumann condition as $-\partial_tu|_{t=0}=g$.


Spectral calculus suggests the following Neumann extension:
\[
u(\cdot,t)=\mathcal P_t\mathcal L^{-1/2}g
=\int_t^\infty \mathcal P_sg\,ds,
\qquad -\partial_tu(\cdot,t)=\mathcal P_tg.
\]
The normal component of the gradient is therefore controlled directly
by the Poisson semigroup, whereas the spatial component involves the Riesz
transform $\nabla_x\mathcal L^{-1/2}$.  Our main new result is a
Whitney-averaged estimate for the full space--time gradient; its spatial
part is Lemma~\ref{lem:Cotlar-Whitney}.  We prove this estimate directly
from the Dirichlet-form structure.  To our knowledge, it is new even for
concrete non-Euclidean models such as sub-Laplacians on Carnot groups.  The
Hardy-space result below exponent one and the normalized uniqueness theorem
then follow from this estimate and a spectral-band argument.

The main analytic task is to control both gradient components by the
Whitney-averaged non-tangential maximal function and to recover the boundary
datum from the normal derivative, equivalently the conormal derivative in
the vertical direction.  The volume normalization in
\eqref{N2-def} is essential on a merely doubling space: replacing it by
$t^{-Q}$ would implicitly impose Ahlfors regularity.  The tent-space
viewpoint goes back to Coifman, Meyer and Stein \cite{CMS}; Russ
\cite{Russ} developed its atomic formulation on spaces of homogeneous
type.

For $0<p\le1$, the natural boundary data space is not the geometric
Hardy space but the operator-adapted space $H_{\mathcal L}^p(X)$.  For
$f\in L^2(X)$, set
\[
 S_{\mathcal L}f(x)
 :=\left(\int_0^\infty\frac1{\mu(B(x,t))}\int_{B(x,t)}
 \bigl|t^2\mathcal L e^{-t^2\mathcal L}f(y)\bigr|^2\,d\mu(y)
 \frac{dt}{t}\right)^{1/2}.
\]
We define $H_{\mathcal L}^p(X)$ as the completion of
\[
 \bigl\{f\in L^2(X):S_{\mathcal L}f\in L^p(X)\bigr\}
\]
with respect to the quasi-norm
$\|f\|_{H_{\mathcal L}^p(X)}:=\|S_{\mathcal L}f\|_{L^p(X)}$.
The square function above uses cones of aperture one; by doubling, every
fixed positive aperture gives an equivalent quasi-norm.

The Schr\"odinger-adapted $H^1$ theory goes back to Dziuba\'nski and
Zienkiewicz \cite{DziubanskiZienkiewicz}, and the corresponding BMO theory
was developed in \cite{DziubanskiEtAl}.  Hardy spaces associated with
nonnegative self-adjoint operators in the general Davies--Gaffney setting,
together with their Hardy--BMO theory, were developed in
\cite{DuongYan,HLMY}.  The heat-square-function/atomic equivalence, and in
particular the atomic decomposition used in the present paper, is the one
proved by Duong and Li \cite[Theorem~3.12]{DuongLi}.  For localized Hardy
spaces associated with admissible functions on RD-spaces, see Yang and
Zhou \cite{YangZhou}.  Related Poisson extension and trace results appear
in \cite{DuongYanZhang,JiangLi}.  In particular, Jiang and Li
\cite{JiangLi} studied the Dirichlet problem in the same doubling
Dirichlet-space framework, providing a natural counterpart to the Neumann
problem considered here.

\subsection{Main results and outline}

We first state the regularity theorem for Lebesgue-space data.

A solution $u\in\mathfrak R^p$ is \emph{normalized} if
\[
 \langle u(\cdot,t),\phi\rangle\longrightarrow0\qquad(t\to\infty)
\]
for every $\phi\in\mathscr D(\mathscr E)\cap C_c(X)$ if $p>1$, and for
every $\phi\in\mathscr T_{\L,p}$ if $0<p\le1$.  In the latter case, the
pairing and convergence are understood in $\mathscr T_{\L,p}'$.  The test
space $\mathscr T_{\L,p}$, defined in {Subsection~\ref{sec:Hardy-prelim}}, separates the locally
$L^2$ slices considered below.

\begin{thm}\label{thm:Lp}
Under the standing strongly regular Dirichlet-space assumptions, assume
\eqref{eq:doubling} and \eqref{P2}, and suppose
$0\not\equiv V\in RH_q(X)\cap A_\infty(X)$ with $q\geq(Q+1)/2$.
Let $1<p\leq2$ and $g\in L^p(X)$.  Then the problem
\begin{equation*}
\partial_{tt}u-\mathcal Lu=0\quad\text{on }X\times\mathbb R_+,
\qquad -\left.\partial_tu\right|_{t=0}=g,
\end{equation*}
has a unique normalized solution in $\mathfrak R^p$.  For
spectrally localized data, the solution is
\begin{equation*}
u(\cdot,t)=\mathcal P_t\mathcal L^{-1/2}g
=\int_t^\infty\mathcal P_rg\,dr,
\end{equation*}
For general data, the integral is interpreted locally as in
Lemma~\ref{lem:Poisson-construction}.  Moreover,
\begin{equation}\label{Lp-main-estimate}
 \|u\|_{\mathfrak{R}^{p}} \leq C_{p}\|g\|_{L^{p}(X)}.
\end{equation}

If $p=2$ and, in addition,
\begin{equation}\label{q-weighted}
q \geq q_{*}:=\max \left\{2, \frac{2 Q}{3}\right\},
\end{equation}
then, for every $0\leq\sigma\leq1$, the same solution belongs to
$\mathfrak N_\sigma^2$ and satisfies
\[
 \|u\|_{\mathfrak{N}_{\sigma}^{2}} \leq C_{\sigma}\|g\|_{L^{2}(X)}.
\]
For each such $\sigma$, the solution is unique in
$\mathfrak N_\sigma^2$ without any additional normalization condition.
\end{thm}
For $p>1$, the boundary condition
$-\partial_tu|_{t=0}=g$ is understood as convergence in $L^p(X)$.

At the endpoint, the boundary data belong to a Hardy space adapted to
the operator.

\begin{thm}\label{thm:Hp}
Under the standing strongly regular Dirichlet-space assumptions, assume
\eqref{eq:doubling} and \eqref{P2}, and let
$0\not\equiv V\in RH_q(X)\cap A_\infty(X)$ with $q\ge(Q+1)/2$.  Let
\begin{equation}\label{Hp-range}
0<p \leq 1,
\end{equation}
and let $g\in H_{\mathcal L}^p(X)$.  Then the Neumann problem above
has a unique normalized solution in $\mathfrak R^p$.  The solution is
defined from the Poisson semigroup formula by atomic completion and
satisfies
\[
 \|u\|_{\mathfrak{R}^{p}} \leq C_{p}\|g\|_{H_{\mathcal{L}}^{p}(X)}.
\]
\end{thm}
For $0<p\le1$, the boundary condition
$-\partial_tu|_{t=0}=g$ means convergence to $g$ in the $\L$-adapted
distribution topology $\mathscr T_{\L,p}'$ introduced in
{Subsection~\ref{sec:Hardy-prelim}}.  This is the natural well-posedness topology for the
local-energy solution class: it makes every spectral-band pairing in the
representation argument continuous.  Although this topology is weaker
than the Hardy quasi-norm topology, the canonical Poisson solution satisfies
$\Pp_tg\to g$ in $H_\L^p$ by strong continuity on the square-function
completion.  Requiring the same stronger convergence for every competing
solution is unnecessary for uniqueness.

Both the topology and the resulting solution are independent of the
admissible atomic order.  Indeed, constructions made with two admissible
orders agree on $H_\L^p\cap L^2$ and therefore, by the uniform estimates
below, on the completion.  The normalization excludes a $t$-independent,
weakly $\L$-harmonic summand.  No normalization is required in
$\mathfrak N_\sigma^2$, because the second term in its norm already rules
out every nonzero $t$-independent summand.

\subsection{Concrete consequences and scope}
With Theorems \ref{thm:Lp} and \ref{thm:Hp}, we have the following corollaries.
\begin{cor}\label{cor:manifold}
Let $M$ be a complete connected Riemannian manifold whose volume is
doubling and which supports the scale-invariant $L^2$ Poincar\'e
inequality.  Let $L=-\Delta_M$ and let
$0\not\equiv V\in RH_q(M)\cap A_\infty(M)$ with
$q\ge(Q+1)/2$.  Then Theorems~\ref{thm:Lp} and \ref{thm:Hp} hold on $M$.
In particular, every potential satisfying $0<c\le V\le C<\infty$ is
admissible.
\end{cor}

\begin{cor}\label{cor:carnot}
Let $G$ be a Carnot group with Carnot--Carath\'eodory distance,
Haar measure, homogeneous dimension $Q$, and horizontal sub-Laplacian
\[
 L=-\sum_jX_j^2.
\]
With the horizontal energy form and differential,
$G$ is a strongly regular Dirichlet metric space satisfying the standing
assumptions.  Hence the two main theorems hold for every
$0\not\equiv V\in RH_q(G)\cap A_\infty(G)$ with
$q\ge(Q+1)/2$; bounded potentials with $0<c\le V\le C$ give a concrete
class.  This produces Whitney-averaged full horizontal--vertical gradient
and Hardy-data Neumann estimates in a genuinely non-Euclidean setting.
\end{cor}

\begin{rem}\label{rem:scope}
The upper endpoint $p=2$ reflects the available lower-range Riesz
transform theory.  On doubling Poincar\'e spaces, the Riesz transform may
fail to be bounded above $2$ without additional geometric assumptions; see
\cite{ACDH,CoulhonDuong}.  Our argument therefore does not extend the
theorem beyond $p=2$.  Whether a larger range holds under stronger
hypotheses remains open.

The case $V\equiv0$ also requires a different formulation.  In that case,
the critical radius is infinite, the potential-weighted mean and the
present Liouville normalization are no longer available, and constants
become zero modes.  A zero-potential result must therefore be stated modulo
the kernel, or with another normalization.  Even such a result would not
recover the bounded Lipschitz-domain theorem of Dahlberg and Kenig, because
the geometry here remains the product $X\times\mathbb R_+$.
\end{rem}

The remainder of the paper is organized as follows.  Section~2
develops the tools used in the proofs: self-improvement of reverse
H\"older exponents, critical-radius bounds, energy inequalities, semigroup
off-diagonal estimates, and the atomic decomposition of operator-adapted
Hardy spaces.  Section~3 proves the main theorems.  We first solve the
$L^2$ Neumann problem, then establish the endpoint Hardy-space estimate by
an atomic argument, and finally obtain the range $1<p<2$ by interpolation.

\section{Preliminaries and some preparations}\label{sec:prelim}

\subsection{The lower Poincar\'e exponent}

\begin{lem}\label{lem:derived-open-Poincare}
Assume the standing intrinsic-metric compatibility, \eqref{eq:doubling}, and \eqref{P2}.
Then there are exponents $r<2$ arbitrarily close to $2$ and a fixed
$\lambda\ge1$ such that
\begin{equation}\tag{$P_r$}\label{Pr0}
 \left(\frac1{\mu(B)}\int_B|f-f_B|^r\,d\mu\right)^{1/r}
 \le C r_B
 \left(\frac1{\mu(\lambda B)}\int_{\lambda B}|\nabla_xf|^r\,d\mu\right)^{1/r}
\end{equation}
for every $f$ in the local form domain.  In particular, one may and shall
fix such an $r=r_0$ so close to $2$ that
\begin{equation}\label{Pr0-dimension}
 (Q+1)\left(\frac1{r_0}-\frac12\right)<\frac12.
\end{equation}
The product space $X\times\mathbb R$, with product measure and maximum
metric, satisfies the corresponding weak $(P_{r_0})$ inequality.
\end{lem}

\begin{proof}
First, we work with the intrinsic distance $d_{\mathscr E}$. And replacing $d_{\mathscr E}$ by
the quantitatively comparable distance $d$ changes only constants and
fixed dilations.  By \cite[Proposition~2.1]{KoskelaZhou}, on a doubling
intrinsic Dirichlet metric space the carr\'e du champ weak $(1,p)$
Poincar\'e inequality is equivalent to the conjunction of the metric weak
$(1,p)$ Poincar\'e inequality (formulated with upper gradients) and the
quasi-Newtonian property of the form.  Applied at $p=2$, the assumed
\eqref{P2} (whose left side also controls the $L^1$ oscillation by
H\"older) therefore supplies both ingredients. The quasi-Newtonian property
does not depend on $p$.

Completeness and doubling properties now allow us to use  the Keith--Zhong theorem
\cite{KeithZhong}: the metric weak $(1,2)$ inequality improves to a metric
weak $(1,s)$ inequality for some $s<2$.  By H\"older's inequality it then
holds with every gradient exponent $a\in(s,2)$.  The standard Sobolev
improvement of a weak $(1,a)$ inequality on a doubling space gives
\[
 \left(\frac1{\mu(B)}\int_B|f-f_B|^b\,d\mu\right)^{1/b}
 \le C r_B\left(\frac1{\mu(\lambda B)}\int_{\lambda B}g^a\,d\mu\right)^{1/a}
\]
for $a\le b<a^*=Qa/(Q-a)$ when $a<Q$, and for every finite
$b\ge a$ when $a\ge Q$.  Choose $a<r<2$ sufficiently close to $2$,
then $r<a^*$, and H\"older's inequality on the right gives the same estimate with
exponent $r$.  Taking for $g$ the quasi-Newtonian representative of
$|\nabla_xf|$ and using again \cite[Proposition~2.1]{KoskelaZhou}
 yields \eqref{Pr0}.  Since $r$ can be chosen arbitrarily close to
$2$, \eqref{Pr0-dimension} follows.

The passage from Lipschitz functions to the local form domain uses
the identification with $N_{\rm loc}^{1,2}$ and local Lipschitz
density under doubling and $(P_2)$; see the density argument in
\cite[Section~2]{KoskelaZhou}. On a fixed enlarged ball, approximate
a cutoff of $f$ in the form norm. Both functions and differentials
then converge in $L^r$ for $r<2$ by finite measure and H\"older.
Pass to the limit in the displayed inequality. Under metric
comparability $c\,d\le d_{\mathscr E}\le C\,d$, replace the intrinsic
dilation by at most $(C/c)$ times that dilation and fix it once.

Finally, on $X\times\mathbb R$ we use the product form
\[
 \mathscr E_\times(F,H)=\int_{\mathbb R}\mathscr E(F(\cdot,s),
 H(\cdot,s))\,ds+
 \int_{X\times\mathbb R}\partial_sF\,\overline{\partial_sH}\,d\mu ds
\]
with domain obtained by closing compactly supported product-form
functions in the associated form norm.  The product measure is doubling
of order $Q+1$.  Tensorizing the upper-gradient inequality with the
one-dimensional Poincar\'e inequality and applying Fubini gives, for one
fixed $\lambda_\times\ge1$,
\[
 \left(\frac1{\nu(D)}\iint_D|F-F_D|^r\,d\nu\right)^{1/r}
 \le C r_D\left(\frac1{\nu(\lambda_\times D)}
 \iint_{\lambda_\times D}|D F|^r\,d\nu\right)^{1/r},
\]
where $d\nu=d\mu\,ds$ and
$|DF|=(|\mathbf dF|^2+|\partial_sF|^2)^{1/2}$.  The same tensorization
followed by the doubling Sobolev improvement gives exponent
$r_\times^*=(Q+1)r/(Q+1-r)$ when $r<Q+1$, and every finite exponent when
$r\ge Q+1$, with the same fixed dilation after enlargement.  These are
the precise product inequalities used below.
\end{proof}

\subsection{The endpoint reverse H\"older exponent}

The auxiliary estimates in the literature are often stated with the strict
condition $q>(Q+1)/2$.  This causes no loss at the endpoint in the main
theorems.

\begin{lem}\label{lem:self-improve}
Under the standing assumptions, if
$V\in RH_q(X)\cap A_\infty(X)$ with $q>1$, then there exists
$\varepsilon>0$ such that $V\in RH_{q+\varepsilon}(X)$.
Consequently, if $Q>1$ and $q\ge(Q+1)/2$, one may fix
\begin{equation}\label{q0-choice}
 q_0>\frac{Q+1}{2}\quad\hbox{such that}\quad V\in RH_{q_0}(X).
\end{equation}
\end{lem}

\begin{proof}
This is Gehring's self-improvement theorem on spaces of homogeneous type.
The last assertion follows because $(Q+1)/2>1$: Gehring's theorem
improves the endpoint membership $RH_{(Q+1)/2}$ to
$RH_{(Q+1)/2+\varepsilon}$.  This is exactly the endpoint-improvement step
used in the proof of the critical-radius estimates in \cite{JiangLi}.
\end{proof}

From now on, $q_0$ is fixed as in \eqref{q0-choice}.  All auxiliary results
requiring a strict reverse H\"older exponent are applied with $q_0$, not
with the original endpoint exponent.

\subsection{Critical radius and energy inequalities}

\begin{lem}\label{lem:rho}
There are $C>0$ and $k_0\ge1$ such that
\[
 C^{-1}\rho(x)\left(1+\frac{d(x,y)}{\rho(x)}\right)^{-k_0}
 \le\rho(y)\le
 C\rho(x)\left(1+\frac{d(x,y)}{\rho(x)}\right)^{k_0/(k_0+1)}.
\]
Moreover,
\[
 \frac{r^2}{\mu(B(x,r))}\int_{B(x,r)}V\,d\mu
 \le C
 \begin{cases}
 (r/\rho(x))^{2-Q/q_0},&r<\rho(x),\\
 (r/\rho(x))^{k_1},&r\ge\rho(x),
 \end{cases}
\]
for some $k_1>0$.
There is also a countable critical-ball covering
$\{B(x_j,\rho(x_j))\}_j$ of $X$ such that every fixed dilation has bounded
overlap:

\begin{equation*}
 \sum_j\mathbf1_{\tau B(x_j,\rho(x_j))}\le C_\tau,
 \qquad \tau\ge1.
\end{equation*}

\end{lem}

\begin{proof}
See \cite{YangZhou,JiangLi}.  Notice that the strict inequality needed
there is supplied by Lemma~\ref{lem:self-improve}.  The two exponents in
the comparability estimate are linked through the same admissibility
parameter $k_0$, and the exponent $k_1$ in the large-ball estimate is a
separate growth parameter. The covering follows from a maximal
disjoint subfamily of the balls $B(x,\rho(x)/5)$, the displayed
comparability of $\rho$, and doubling.  Neither this selection argument
nor the cited critical-radius estimates use a reverse-doubling
hypothesis; their inputs here are doubling, $RH_{q_0}$, $A_\infty$, and
the Fefferman--Phong estimate derived below.
\end{proof}

\begin{lem}[Fefferman--Phong inequality]\label{lem:FP}
For $f\in{\mathcal D(\mathscr E)}$,
\begin{equation}\label{FP-X}
 \int_X\frac{|f(x)|^2}{\rho(x)^2}\,d\mu(x)
 \le C\int_X\bigl(|\nabla_xf(x)|^2+V(x)|f(x)|^2\bigr)\,d\mu(x).
\end{equation}
Consequently, if $U\in L^2(X\times\mathbb R_+)$,
$U(\cdot,t)\in{\mathcal D(\mathscr E)}$ for almost every $t$, and
$\partial_tU$, $\nabla_xU$, and $V^{1/2}U$ belong to
$L^2(X\times\mathbb R_+)$.  Then
\begin{equation}\label{FP-product}
 \int_0^\infty\int_X\frac{|U(x,t)|^2}{\rho(x)^2}\,d\mu(x)dt
 \le C\int_0^\infty\int_X
 \bigl(|\nabla_{x,t}U|^2+V|U|^2\bigr)\,d\mu dt.
\end{equation}
\end{lem}

\begin{proof}
Estimate \eqref{FP-X} is the Fefferman--Phong inequality in
\cite{JiangLi}.  Apply it to $U(\cdot,t)$ for almost every $t$, integrate
in $t$, and use $|\nabla_xU|\le|\nabla_{x,t}U|$ to obtain
\eqref{FP-product}.
\end{proof}

We shall use the following enhanced heat-kernel estimate.  If
$K_s^\L(x,y)$ denotes the kernel of $e^{-s\L}$, then for every $N>0$,
\begin{equation}\label{rho-heat-kernel}
 0\le K_s^\L(x,y)
 \le \frac{C_N}{\mu(B(x,\sqrt s))}
 \exp\left(-\frac{d(x,y)^2}{c s}\right)
 \left(1+\frac{\sqrt s}{\rho(x)}
          +\frac{\sqrt s}{\rho(y)}\right)^{-N}.
\end{equation}
This is the critical-radius improvement of the Gaussian upper bound for
Schr\"odinger semigroups; see \cite[Section~3.1]{JiangLi}.  Notice that
the last factor in \eqref{rho-heat-kernel}, rather than the ordinary
Gaussian estimate alone, is what produces arbitrary decay relative to
$\rho$.

\begin{lem}\label{lem:fractional-critical}
Assume \eqref{eq:doubling}, \eqref{P2}, and \eqref{q-weighted}.  Then, for
$0\le\sigma\le1$,
\begin{equation}\label{fractional-critical}
 \bigl\|V^\sigma\rho^{2\sigma-3/2}
        \L^{-3/4}f\bigr\|_2\le C_\sigma\|f\|_2.
\end{equation}
\end{lem}

\begin{proof}

Let $B=B(x_0,r)$ be a critical ball, $r=\rho(x_0)$, and put
$C_0=4B$ and
$C_k=2^{k+2}B\setminus2^{k+1}B$ for $k\ge1$.  If $2\le s<\infty$ and
\begin{equation}\label{local-fractional-range}
 \delta_s:=Q\left(\frac12-\frac1s\right)<\frac32,
\end{equation}
then, for every $A>0$,
\begin{equation}\label{local-fractional}
 \|\mathbf1_B\L^{-3/4}f\|_{L^s}
 \le C_{A,s}r^{3/2}\mu(B)^{1/s-1/2}
 \sum_{k\ge0}2^{-kA}\|f\|_{L^2(C_k)}.
\end{equation}
To verify this estimate, the Gaussian bound, doubling, and
$\rho(x)\simeq r$ on $B$ give, after absorbing polynomial volume losses
by increasing $N$,
\begin{align*}
 \|\mathbf1_Be^{-\tau\L}\mathbf1_{C_k}\|_{2\to s}
 \le{}& C_{N,s}\mu(B)^{1/s-1/2}
 \left(\frac r{\sqrt\tau}\right)^{\delta_s}
 \exp\left(-\frac{c4^kr^2}{\tau}\right)
 \left(1+\frac{\sqrt\tau}{r}\right)^{-N}.
\end{align*}
For $k=0$ the exponential is omitted.  Integrating this bound against
$\Gamma(3/4)^{-1}\tau^{-1/4}\,d\tau$ proves
\eqref{local-fractional}, since the integral over $0<\tau<r^2$ is finite
exactly under \eqref{local-fractional-range}, while the critical-radius
factor controls $\tau>r^2$ and gives arbitrary decay in $k$.

Choose a critical covering
$\{B_j=B(x_j,r_j)\}_j$, $r_j=\rho(x_j)$, for which the balls $4B_j$
have bounded overlap.  Lemma~\ref{lem:rho} and doubling property \eqref{eq:doubling} also give, for
some $D_0>0$,
\begin{equation}\label{critical-overlap}
 \sum_j\mathbf1_{2^{k+2}B_j}\le C2^{kD_0},\qquad k\ge0.
\end{equation}
Taking $s=2$ in \eqref{local-fractional}, using
$\rho\simeq r_j$ on $B_j$, and then using \eqref{critical-overlap} with
$A>D_0+2$, we obtain
\begin{equation}\label{rho-fractional}
 \|\rho^{-3/2}\L^{-3/4}f\|_2\le C\|f\|_2.
\end{equation}

For the other endpoint, \eqref{q-weighted} and Gehring's theorem give
\begin{equation*}
 q_1>\max\{2,2Q/3\}\quad\hbox{such that}\quad V\in RH_{q_1}(X).
\end{equation*}
Set $s=2q_1/(q_1-2)$.  Then
$\delta_s=Q/q_1<3/2$, so \eqref{local-fractional} applies.  Moreover,
the reverse H\"older estimate and the definition of a critical ball give
\[
 \|V\|_{L^{q_1}(B_j)}
 \lesssim \mu(B_j)^{1/q_1}r_j^{-2}.
\]
H\"older's inequality, \eqref{local-fractional}, and
$1/2=1/q_1+1/s$ therefore yield
\[
 \|V\rho^{1/2}\L^{-3/4}f\|_{L^2(B_j)}
 \le C_A\sum_{k\ge0}2^{-kA}\|f\|_{L^2(C_{j,k})},
\]
where $C_{j,0}=4B_j$ and
$C_{j,k}=2^{k+2}B_j\setminus2^{k+1}B_j$ for $k\ge1$.
After squaring and summing in $j$, \eqref{critical-overlap} gives
\begin{equation}\label{V-fractional}
 \|V\rho^{1/2}\L^{-3/4}f\|_2\le C\|f\|_2.
\end{equation}

We finish the interpolation with an explicit truncation.  Put
\[
 w_0=\rho^{-3/2},\qquad w_1=V\rho^{1/2},\qquad
 \omega=\frac{w_1}{w_0}=V\rho^2,
\]
and $E_N=\{N^{-1}\le\omega\le N\}$.  Since $V>0$ almost everywhere and
$0<\rho<\infty$, the sets $E_N$ increase to a set of full measure.  For
spectrally localized $f$, define
\[
 T_z^{(N)}f=\mathbf1_{E_N}\omega^z w_0\L^{-3/4}f,
 \qquad0\le\Re z\le1.
\]
This is an admissible analytic family because $\omega$ is bounded above
and below on $E_N$.  On the line $\Re z=0$, its norm is bounded by
\eqref{rho-fractional}, and on $\Re z=1$, it is bounded by
\eqref{V-fractional}.  The factors $\omega^{i\operatorname{Im}z}$ have
modulus one, so both bounds are uniform in $N$ and in the imaginary
part.  Stein's interpolation at $z=\sigma$ gives
\[
 \|\mathbf1_{E_N}V^\sigma\rho^{2\sigma-3/2}
       \L^{-3/4}f\|_2\le C_\sigma\|f\|_2.
\]
Let $N\to\infty$ and apply Fatou's lemma.  We then remove the spectral
localization by density.  This proves \eqref{fractional-critical}.
\end{proof}

\begin{rem}\label{rem:qsharp}
Locally, $\L^{-3/4}$ has the scaling of a fractional integral of order
$3/2$.  The preceding H\"older argument for multiplication by $V$
requires $q\ge2$ when $Q\le3$ and $q\ge2Q/3$ when $Q>3$.  Thus the
assumption $q\ge(Q+1)/2$ alone does not give the estimate with
$\sigma=1$ except in the borderline dimension $Q=3$.  For a fixed
$\sigma$, the same proof only requires
$q\ge\max\{2\sigma,2\sigma Q/3\}$.
These thresholds are sufficient conditions produced by the local
fractional-integral estimate in Lemma~\ref{lem:fractional-critical}; we do
not claim that they are sharp.  The proof below gives a
potential-weighted estimate only at $p=2$, where the spectral square
function and the multiplication estimate are both Hilbert-space bounds.
The atomic and interpolation arguments for $p<2$ control the full
gradient but do not provide an analogue of this weighted operator bound.
Whether the weighted estimate persists for $p<2$, or under a weaker
reverse H\"older threshold, remains open.
\end{rem}

\begin{lem}[Caccioppoli inequality]\label{lem:Caccioppoli}
Let $U$ be a weak solution of
$\partial_{tt}U-\L U=0$ in $2D$, where
$D=B(x_0,r)\times(t_0-r,t_0+r)\subset X\times\mathbb R_+$.
Then
\begin{equation*}
 \int_D\bigl(|\nabla_{x,t}U|^2+V|U|^2\bigr)\,d\mu dt
 \le\frac{C}{r^2}\int_{2D}|U|^2\,d\mu dt.
\end{equation*}
If $2D$ meets $t=0$ and the Neumann datum vanishes on the base of $2D$,
the same estimate follows by even reflection in $t$.
\end{lem}

\begin{proof}
Test the weak equation with $\eta^2U$, where $\eta$ is a Lipschitz cutoff
for $D\subset2D$, and absorb the mixed term.  For a boundary cylinder,
the zero-Neumann condition makes the even reflection a weak solution on the
reflected cylinder.
\end{proof}

\begin{lem}\label{lem:Liouville}
Let $h$ be a global weak solution of $\L h=0$.  Suppose that $h$ has
polynomial $L^2$ growth, i.e.,  for some $x_0\in X$ and some $A,C_A>0$,
\begin{equation}\label{polynomial-growth}
 \int_{B(x_0,R)}|h|^2\,d\mu\le C_A(1+R)^A,
 \qquad R\ge1.
\end{equation}
Then $h=0$ almost everywhere.
\end{lem}

\begin{proof}
Put $H(R)=\int_{B(x_0,R)}|h|^2\,d\mu$.  Let $\eta$ be a Lipschitz
cutoff which equals one on $B(x_0,R)$ and is supported in
$B(x_0,2R)$.  The elliptic version of the Caccioppoli argument in
Lemma~\ref{lem:Caccioppoli}, applied once more on a slightly larger ball,
and the Fefferman--Phong inequality give
\begin{align}
 \int_{B(x_0,R)}\frac{|h|^2}{\rho^2}\,d\mu
 &\le \int_X\frac{|\eta h|^2}{\rho^2}\,d\mu\notag\\
 &\lesssim \int_X\bigl(|\nabla_x(\eta h)|^2
                    +V|\eta h|^2\bigr)\,d\mu
 \lesssim R^{-2}H(4R).
 \label{Liouville-FP-Caccioppoli}
\end{align}
All tests are legitimate first for local form-domain truncations of $h$, and
the displayed estimate then follows by the usual cutoff limit.

Let $k_0$ be the admissibility exponent in Lemma~\ref{lem:rho} and set
$\vartheta=k_0/(k_0+1)<1$.  For $x\in B(x_0,R)$, Lemma~\ref{lem:rho} gives
\[
 \rho(x)\le C\rho(x_0)
 \left(1+\frac R{\rho(x_0)}\right)^\vartheta.
\]
Consequently, after increasing a fixed $R_0$ if necessary,
\eqref{Liouville-FP-Caccioppoli} implies
\begin{equation*}
 H(R)\le C R^{-\varepsilon}H(4R),
 \qquad R\ge R_0,
 \qquad \varepsilon=2(1-\vartheta)=\frac2{k_0+1}>0.
\end{equation*}
Iterating $m$ times and using \eqref{polynomial-growth},
\[
 H(R)
 \le C^mR^{-m\varepsilon}
 4^{-\varepsilon m(m-1)/2}H(4^mR)
 \le C_A C^mR^{A-m\varepsilon}
 4^{mA-\varepsilon m(m-1)/2}.
\]
For fixed $R\ge R_0$, the last expression tends to zero as
$m\to\infty$.  Hence $H(R)=0$, and exhaustion of $X$ proves the lemma.
\end{proof}

\subsection{Semigroup off-diagonal estimates}

We keep the two generators distinct: $L$ is the base Dirichlet
generator and $\L=L+V$ is the Schr\"odinger operator.  Write
$p_t^L(x,y)$ for the heat kernel of $e^{-tL}$ and
$K_t^\L(x,y)$ for that of $e^{-t\L}$.  Gaussian bounds obtained directly
from doubling and $(P_2)$ concern $p_t^L$; domination gives the ordinary
Gaussian upper bound for $K_t^\L$, while
\eqref{rho-heat-kernel} is the additional critical-radius improvement for
$K_t^\L$.

The assumptions \eqref{eq:doubling} and \eqref{P2} give Gaussian heat-kernel bounds
for $e^{-tL}$.  By domination and subordination, the Schr\"odinger Poisson
semigroup has volume-normalized off-diagonal bounds.  We use them only in
the following integrated form.

\begin{lem}\label{lem:poisson-OD}
Let $E,F\subset X$ be closed and $d(E,F)=d>0$.
Then
\begin{equation}\label{poisson-OD-zero}
 \|\mathbf1_E\Pp_t\mathbf1_F\|_{2\to2}
 \le C\left(1+\frac d t\right)^{-1}.
\end{equation}
More generally, if $\alpha>0$ and $0<N<2\alpha$, then
\begin{equation}\label{poisson-OD}
 \|\mathbf1_E(t^2\L)^\alpha\Pp_t\mathbf1_F\|_{2\to2}
 \le C_{\alpha,N}\left(1+\frac d t\right)^{-N}.
\end{equation}
Thus the available order is determined by the vanishing of the
multiplier at the origin; in particular, no arbitrary-order estimate is
asserted for $\Pp_t$ itself.
\end{lem}

\begin{proof}
Estimate \eqref{poisson-OD-zero} follows by integrating the
volume-normalized Poisson kernel estimate obtained from heat
subordination.  For \eqref{poisson-OD}, write
$(t^2\L)^\alpha e^{-t\sqrt\L}$ by the heat-subordination formula, use
the Davies--Gaffney estimate for the heat factors, and split the heat
parameter at $d^2$.  The part below $d^2$ is exponentially small; on the
remaining part the factor $(t^2\L)^\alpha$ gives every power strictly
smaller than $2\alpha$.  This is the standard holomorphic functional
calculus off-diagonal estimate; see \cite[Sections~3--4]{HLMY}.
\end{proof}

Let $E,F\subset X$ be closed and put $d=d(E,F)$.  Then, for every
$\tau>0$,
\begin{equation*}\tag{DG}\label{heat-gradient-DG}
\begin{aligned}
 &\|\mathbf1_Ee^{-\tau\L}\mathbf1_F\|_{2\to2}
 +\|\mathbf1_E\tau\L e^{-\tau\L}\mathbf1_F\|_{2\to2}\\
 &\qquad
 +\|\mathbf1_E\sqrt\tau\,\nabla_xe^{-\tau\L}
       \mathbf1_F\|_{2\to2}
 \le C\exp\left(-c\frac{d^2}{\tau}\right).
\end{aligned}
\end{equation*}
The first term is the Davies--Gaffney estimate for the Schr\"odinger
form $\mathscr E_V$ (it also follows from semigroup domination), and the
second is its standard analytic-semigroup, or Phragm\'en--Lindel\"of,
consequence; see \cite[Section~2]{HLMY}.  For the gradient term one
repeats the cutoff-energy proof of
\cite[(3.1), Section~3.1]{ACDH}.  Indeed, if
$u=e^{-\tau\L}f$ and a Lipschitz cutoff $\eta$ separates $E$ from
$\operatorname{supp}f\subset F$, then testing
$\L u$ against $\eta^2u$ and absorbing the mixed term gives
\[
 \tau\int\eta^2|\nabla_xu|^2\,d\mu
 \lesssim \tau\int|\nabla_x\eta|^2|u|^2\,d\mu
       +\|\eta u\|_2\|\eta\tau\L u\|_2.
\]
The potential contribution $\tau\int V\eta^2|u|^2$ is nonnegative
and remains on the left.  The first two bounds in
\eqref{heat-gradient-DG} now give the claimed exponential decay; when
$d\le\sqrt\tau$, the global energy estimate gives the result directly.
Thus the gradient Davies--Gaffney bound is a separate off-diagonal input, and
it is not tacitly contained in the on-diagonal estimate used for the
Riesz-transform bound below.

\begin{lem}[Smooth spectral multipliers]\label{lem:smooth-multipliers}
Fix $0<a<b<\infty$ and $K,H\ge0$. There are an integer
$J=J(K,H)$ and $C=C(a,b,K,H)$, also depending on the structural
constants, such that, for $q\in C_c^\infty((a,b))$, $T>0$,
closed sets $E,F$, and $d=d(E,F)$,
\begin{equation}\label{smooth-multiplier-OD}
 \begin{split}
 &\|\mathbf1_E(T\L)^Kq(T\L)\mathbf1_F\|_{2\to2}\\
 &\quad+\|\mathbf1_E\sqrt T\,\mathbf d(T\L)^Kq(T\L)\mathbf1_F\|_{2\to2}
 \le C\|q\|_{C^J}(1+d/\sqrt T)^{-H}.
 \end{split}
\end{equation}
If $h$ is supported in a ball $B_0$ and
$\rho_{B_0}=\sup_{B_0}\rho$, the right side may additionally be
multiplied by $(1+\sqrt T/\rho_{B_0})^{-H}$, with $F=B_0$.
In particular, for every $N\ge0$ and $x_0\in B_0$,
\begin{equation}\label{smooth-multiplier-weighted}
 \begin{split}
 &\|(1+d(\cdot,x_0))^N(I+\L)^Kq(T\L)h\|_2\\
 &\quad+\sqrt T\|(1+d(\cdot,x_0))^N
       \mathbf d(I+\L)^Kq(T\L)h\|_2\\
 &\le C\|q\|_{C^J}(1+T^{-1})^K
 (1+r_{B_0}+\sqrt T)^N
 (1+\sqrt T/\rho_{B_0})^{-H}\|h\|_2 ,
 \end{split}
\end{equation}
where $J$ can be increased as a function of $N$ and $H$.
\end{lem}
\begin{proof}
Here the arbitrary off-diagonal order is a smooth functional-calculus
statement, separate from Lemma~\ref{lem:poisson-OD}.
Extend $e^\lambda\lambda^Kq(\lambda)$ smoothly by zero to the real
line and use Fourier inversion. The resulting operators are
$e^{-(1-i\xi)T\L}$. Analytic continuation of the Davies--Gaffney
bound and the cutoff-energy argument for its gradient give, for
any fixed $H$,
\[
 \|\mathbf1_Ee^{-(1-i\xi)T\L}\mathbf1_F\|_{2\to2}
 +\|\mathbf1_E\sqrt T\,\mathbf d e^{-(1-i\xi)T\L}\mathbf1_F\|_{2\to2}
 \le C_H(1+|\xi|)^{c_H}(1+d/\sqrt T)^{-H}.
\]
One obtains this form from the complex-time Gaussian decay by
$e^{-u}\le C_H(1+u)^{-H}$; the local energy estimate changes only
$c_H$. Integrating the Fourier transform, whose weighted $L^1$
norm is bounded by finitely many derivatives, proves
\eqref{smooth-multiplier-OD}.

To obtain the critical-radius factor, factor off $e^{-T\L/2}$.
The enhanced heat kernel \eqref{rho-heat-kernel}, symmetry, and Schur's
test yield
\[
 \|e^{-T\L/2}\mathbf1_{B_0}\|_{2\to2}
 \le C_N(1+\sqrt T/\rho_{B_0})^{-N}.
\]
The complementary multiplier, and its scaled gradient, are bounded
on $L^2$ by the spectral theorem and the form inequality.
Thus there is a critical-radius bound without a distance factor.
Combine it with \eqref{smooth-multiplier-OD} at order $2H$ using
$\min\{u,v\}\le(uv)^{1/2}$. This proves the joint bound.
Finally decompose space into annuli at scale $r_{B_0}+\sqrt T$,
take the distance order larger than $N+1$, and sum the squared
estimates. On the fixed spectral interval, $(1+\lambda/T)^K$
costs at most $C(1+T^{-1})^K$ in each required derivative.
This proves \eqref{smooth-multiplier-weighted}.
\end{proof}

\begin{lem}\label{lem:Riesz-lower-range}
For every $1<r\le2$,
\begin{equation}\label{abstract-Riesz-lower-range}
 \|\mathbf d\L^{-1/2}f\|_{L^r(X;T^*X)}
 \le C_r\|f\|_{L^r(X)}
 \qquad(f\in L^2(X)\cap L^r(X)).
\end{equation}
\end{lem}

\begin{proof}
We record why the lower-range Riesz theorem, usually stated for complete
Riemannian manifolds, applies in the present Dirichlet-form setting.  The
proof of \cite[Theorem~1.1]{CoulhonDuong} uses only the Calder\'on--Zygmund
decomposition on the doubling space, the on-diagonal heat-kernel bound,
$L^2$ analyticity, and the cutoff energy estimate for the gradient.  The
first three ingredients follow here from \eqref{eq:doubling}, \eqref{P2}, and
semigroup domination.  For the fourth, if $u=e^{-t\L}f$ and $\eta$ is a
Lipschitz cutoff, strong locality and the carr\'e du champ identity give
\begin{equation*}
 t\int\eta^2|\nabla_xu|^2\,d\mu
 \le C t\int|\nabla_x\eta|^2|u|^2\,d\mu
   +C\|\eta u\|_2\|\eta t\L u\|_2.
\end{equation*}
The term $t\int V\eta^2|u|^2$ has the favorable sign and is retained on
the left before being dropped.  We give the two estimates needed
to transfer the remaining Calder\'on--Zygmund argument to the present
setting.  Let $f\in L^1\cap L^2$ and decompose, at height $\alpha$,
\[
 f=g+\sum_i b_i,
\]
where $b_i$ is supported in $B_i=B(x_i,r_i)$,
$\|b_i\|_1\le C\alpha\mu(B_i)$,
$\sum_i\mu(B_i)\le C\alpha^{-1}\|f\|_1$, and the $B_i$ have bounded
overlap.  Put $R=\mathbf d\L^{-1/2}$ and choose an integer $m$ larger
than the fixed doubling losses.  We include the calculation that
produces the decay used below.  In the weak $L^2$ sense,
\[
 R(I-e^{-r_i^2\L})^mb_i
 =\frac1{\sqrt\pi}\int_0^\infty
 \nabla_xe^{-u\L}(I-e^{-r_i^2\L})^mb_i\,\frac{du}{\sqrt u}.
\]
For $0<u<r_i^2$, expand the finite difference and separate the term
$k=0$ from the terms $1\le k\le m$.  The $k=0$ term has heat time $u$
and hence the factor $e^{-c4^jr_i^2/u}$.  For $k\ge1$ the heat time is
$u+kr_i^2\simeq r_i^2$. The gradient Davies--Gaffney estimate and
\[
 \int_0^{r_i^2}\frac{du}{\sqrt u\sqrt{u+kr_i^2}}\le C_k
\]
give $Ce^{-c_k4^j}$.  For $u\ge r_i^2$, the $m$th finite difference is
bounded by $C_m(r_i^2/u)^m$ by analyticity.  Combining these facts with
the on-diagonal $L^1$-to-$L^2$ heat estimate gives, on
$C_{ij}=2^{j+1}B_i\setminus2^jB_i$,
\begin{align*}
 &\|\mathbf1_{C_{ij}}R(I-e^{-r_i^2\L})^mb_i\|_2\\
 &\quad\le
 \frac{C\|b_i\|_1}{\mu(2^jB_i)^{1/2}}
 \left\{
  e^{-c4^j}
  \int_0^{r_i^2}e^{-c4^jr_i^2/u}\,\frac{du}{u}
  +\int_{r_i^2}^\infty
    \left(\frac{r_i^2}{u}\right)^m
    \left(1+\frac{\sqrt u}{2^jr_i}\right)^D
    e^{-c4^jr_i^2/u}\,\frac{du}{u}
 \right\}.
\end{align*}
Here $D$ is a fixed doubling exponent.  The first integral is
exponentially small in $4^j$. Splitting the second integral at
$u=4^jr_i^2$ shows that it is $O(2^{-j\eta})$ once $m>D+2$.
Thus, for $j\ge2$, some $\eta>0$, and $C$ independent of $i$,
\begin{equation}\label{Riesz-bad-annular}
 \bigl\|\mathbf1_{2^{j+1}B_i\setminus2^jB_i}
 R(I-e^{-r_i^2\L})^m b_i\bigr\|_2
 \le C2^{-j\eta}\mu(2^jB_i)^{-1/2}\|b_i\|_1.
\end{equation}
H\"older's inequality on the annuli and summation in $j$ therefore
yield
\begin{equation}\label{Riesz-bad-high}
 \sum_i\bigl\|\mathbf1_{X\setminus4B_i}
 R(I-e^{-r_i^2\L})^m b_i\bigr\|_1
 \le C\sum_i\|b_i\|_1.
\end{equation}
For the complementary part, write
$I-(I-e^{-r_i^2\L})^m$ as a finite linear combination of
$e^{-kr_i^2\L}$, $1\le k\le m$.  For each fixed $k$, the Gaussian
bound and bounded overlap imply, by duality and Cauchy--Schwarz on the
balls,
\[
 \left\|\sum_i e^{-kr_i^2\L}b_i\right\|_2^2
 \le C\alpha\sum_i\|b_i\|_1.
\]
Indeed, decompose the heat kernels over
$2^{\nu+1}B_i\setminus2^\nu B_i$, the Gaussian factors absorb the
doubling loss, while $\|b_i\|_1\le C\alpha\mu(B_i)$ and bounded overlap
control the remaining ball sum.  The $L^2$ form estimate for $R$, and
then the finite sum in $k$, give
\begin{equation}\label{Riesz-bad-low}
 \left\|\sum_i
 R\bigl[I-(I-e^{-r_i^2\L})^m\bigr]b_i\right\|_2^2
 \le C\alpha\sum_i\|b_i\|_1.
\end{equation}
Equations \eqref{Riesz-bad-annular}--\eqref{Riesz-bad-low} are the only
bad-part estimates used in \cite[Theorem~1.1]{CoulhonDuong}.  The good
part satisfies $\|g\|_2^2\le C\alpha\|f\|_1$, while doubling gives
$\mu(\bigcup_i4B_i)\le C\alpha^{-1}\|f\|_1$.  Chebyshev's inequality,
\eqref{Riesz-bad-high}, and \eqref{Riesz-bad-low} now imply
\[
 \mu\bigl(\{x:|\mathbf d\L^{-1/2}f(x)|>\alpha\}\bigr)
 \le \frac C\alpha\|f\|_1.
\]
No coordinate identity is used, since the norm of the module-valued
differential is
\[
 \left(\frac{d\Gamma(u,u)}{d\mu}\right)^{1/2}.
\]
Interpolation with
$\|\mathbf d\L^{-1/2}f\|_2\le\|f\|_2$ proves
\eqref{abstract-Riesz-lower-range}.
\end{proof}

\begin{lem}\label{lem:Cotlar-Whitney}
Let $R=\mathbf d\L^{-1/2}$. There is an exponent $1<r<2$ such that,
for every $f\in L^2(X)$,
\begin{equation}\label{Cotlar-Whitney}
 \N_2(R\Pp_t f)(x)
 \le C_r\left\{
  \mathcal M(|Rf|^r)(x)^{1/r}
  +\mathcal M(|f|^r)(x)^{1/r}\right\}
\end{equation}
for almost every $x\in X$.  In particular,
\begin{equation}\label{R-Poisson-L2}
 \|\N_2(R\Pp_t f)\|_2\le C\|f\|_2.
\end{equation}
The constant depends only on $r$, the doubling and product
Poincar\'e data (including their fixed dilation), the quantitative
metric--form comparability, $C_{RH_{q_0}}$, the $A_\infty$
characteristic of $V$, and the fixed aperture $\kappa$.
\end{lem}

\begin{proof}
 The quadratic form of $\L$ satisfies
\[
 \|\nabla_xh\|_2^2\le
 \mathscr E_V(h,h)=\|\L^{1/2}h\|_2^2.
\]
 The semigroup of $\mathscr E_V$ is submarkovian and is dominated by the
 semigroup of $L$.  Lemma~\ref{lem:Riesz-lower-range} gives
\begin{equation*}
 \|Rf\|_{L^r(X;T^*X)}=\|\mathbf d\L^{-1/2}f\|_{L^r(X;T^*X)}
 \le C_r\|f\|_{L^r(X)},\qquad1<r\le2.
\end{equation*}
 Let $A>2$ be a fixed scale factor large enough to absorb all fixed
 dilations in the weak Poincar\'e and Sobolev inequalities of
 Lemma~\ref{lem:derived-open-Poincare}.  The lemma supplies exponents
 arbitrarily close to $2$ with the same fixed dilation, so choose
 $r=r_0$ sufficiently close to $2$ that
 \begin{equation}\label{Cotlar-r-choice}
  \beta:=Q\left(\frac1r-\frac12\right)<\frac12,
  \qquad
  (Q+1)\left(\frac1r-\frac12\right)<\frac12,
  \qquad A^{2\beta}<2.
 \end{equation}
 The inequality \eqref{Pr0} is  derived from \eqref{eq:doubling} and \eqref{P2}.  The product
 space $X\times\mathbb R$, equipped with the product measure and the
 maximum metric, is doubling of order $Q+1$ and supports the corresponding
 $(P_r)$ inequality.  The second inequality in
 \eqref{Cotlar-r-choice} therefore gives the uniform product
 $L^r$-to-$L^2$ Sobolev--Poincar\'e interpolation used below.  This is the
 precise point at which the derived open Poincar\'e inequality is used.

Put
\[
 I_t=((1-\kappa)t,(1+\kappa)t),\qquad
 \mathcal W_{B,t}(H)=
 \left(\frac1{t\mu(B)}\int_{I_t}\int_B|H_s(z)|^2\,d\mu(z)ds\right)^{1/2}
\]
and
\[
 \operatorname{Av}_r(a;D)=
 \left(\frac1{\mu(D)}\int_D|a|^r\,d\mu\right)^{1/r}.
\]
Fix $x\in X$ with $d(x,y)<\kappa t$, put $B=B(y,\kappa t)$, and set
\[
 \mathfrak M_r f(x)=
 \mathcal M(|Rf|^r)(x)^{1/r}+
 \mathcal M(|f|^r)(x)^{1/r}.
\]
We shall prove
\begin{equation}\label{Cotlar-local-pointwise}
 \mathcal W_{B,t}(R\Pp_s f)\le C\mathfrak M_r f(x).
\end{equation}
It is enough initially to take $f$ spectrally localized.  For the
high-frequency estimate below put $B_j=2^{j+2}B$, set $C_0=B_0$, and
$C_j=B_j\setminus B_{j-1}$ for $j\ge1$.

We record the heat estimate used in both parts of the argument.  The
Gaussian bound, the first and third terms of
\eqref{heat-gradient-DG}, and the factorization
$e^{-u\L}=e^{-u\L/2}e^{-u\L/2}$ imply that there is a doubling-order
constant $D>0$ such that, if $a$ is supported in $C_j$, then
\begin{equation}\label{gradient-heat-annular}
 \frac{\|\mathbf1_B\sqrt u\,\nabla_xe^{-u\L}a\|_2}{\mu(B)^{1/2}}
 \le C2^{jD}\left(1+\frac t{\sqrt u}\right)^D
 \exp\left(-c\frac{4^jt^2}{u}\right)
 \operatorname{Av}_r(a;B_j).
\end{equation}

For $j=0$ the exponential is omitted. Here is the scale dependence.
At heat radius $v=\sqrt u$, the Gaussian bound gives the local
$L^r$-to-$L^2$ cost $\mu(B(z,v))^{1/2-1/r}$; the first heat
factor contributes the gradient Davies--Gaffney estimate.
If $v<t$, covering by $v$-balls and comparing their volumes with
$\mu(B)$ costs a fixed power of $t/v$, and comparison with $B_j$
costs a power of $2^j$. Choose $D$ larger than these doubling
powers. If $v\ge t$, the same comparison costs at most $C2^{jD}$.
Separation for $j\ge1$ leaves $e^{-c4^jt^2/u}$ after this
factorization. This proves \eqref{gradient-heat-annular} in both ranges.
In the subordination integral the small-$u$ loss is controlled by
$e^{-ct^2/u}$ even for $j=0$. For $u\ge t^2$, the finite-difference
factor $(t^2/u)^m$ gives explicitly
\[
 2^{jD}\int_{t^2}^\infty(t^2/u)^m
       e^{-c4^jt^2/u}\,\frac{du}{u}
 \le C_m2^{-j(2m-D)}\quad(j\ge1).
\]
The analogous integral over $u<t^2$ has exponential decay in $j$.
Thus a sufficiently large finite difference absorbs the polynomial
losses, with constants independent of $j,t$.

Choose an integer $m>D+2$, and write
\[
 Q_t=(I-e^{-t^2\L})^m,\qquad A_t=I-Q_t.
\]
For the high-frequency part, subordination gives
\[
 \L^{-1/2}\Pp_s
 =\frac1{\sqrt\pi}\int_0^\infty
 u^{-1/2}e^{-s^2/(4u)}e^{-u\L}\,du.
\]
After expanding $Q_t$ and translating $u$ in each term, this becomes
\begin{equation}\label{finite-difference-representation}
 RQ_t\Pp_s a
 =\frac1{\sqrt\pi}\int_0^\infty
 \gamma_{s,t}(u)\sqrt u\,\nabla_xe^{-u\L}a\,\frac{du}{u},
\end{equation}
where
\[
 \gamma_{s,t}(u)=
 \sum_{k=0}^m(-1)^k\binom{m}{k}\mathbf1_{\{u>kt^2\}}
 \left(\frac{u}{u-kt^2}\right)^{1/2}
 \exp\left(-\frac{s^2}{4(u-kt^2)}\right).
\]
Since $s\in I_t$, Taylor's formula for the $m$th finite difference
gives
\begin{equation}\label{finite-difference-bound}
 |\gamma_{s,t}(u)|\le C_m
 \begin{cases}
  e^{-ct^2/u},&0<u\le2mt^2,\\
  (t^2/u)^m,&u>2mt^2.
 \end{cases}
\end{equation}
The first bound also controls the apparent singularities at $u=kt^2$.
Apply \eqref{gradient-heat-annular} in
\eqref{finite-difference-representation}, use
\eqref{finite-difference-bound}, and split the $u$-integral at
$u=4^jt^2$.  The two elementary integrals give, after decreasing
$\eta>0$ if necessary,
\begin{equation*}
 \mathcal W_{B,t}(RQ_t\Pp_s f)
 \le C\sum_{j\ge0}2^{-j\eta}
 \operatorname{Av}_r(f;B_j).
\end{equation*}
The choice $m>D+2$ makes the large-$u$ geometric series convergent.
Because $d(x,y)<\kappa t$, every $B_j$ is contained in a ball centred
at $x$ with comparable radius.  Consequently
\begin{equation}\label{Cotlar-high-pointwise}
 \mathcal W_{B,t}(RQ_t\Pp_s f)\le C\mathfrak M_r f(x).
\end{equation}

It remains to treat the regularized part.  Since
\[
 A_t=\sum_{k=1}^m(-1)^{k+1}\binom{m}{k}e^{-kt^2\L},
\]
it is enough to prove, uniformly for $1\le k\le m$, that
\begin{equation}\label{low-frequency-regularization-new}
 \mathcal W_{B,t}(Re^{-kt^2\L}\Pp_s f)
 \le C\mathfrak M_r f(x).
\end{equation}
The proof is carried out on the reflected product space, and this keeps the
spatial and vertical cutoffs at the same scale.

Let $h=\L^{-1/2}f$ and define on $X\times\mathbb R$
\begin{equation*}
 W(z,s)=e^{-kt^2\L}\Pp_{|s|}h(z),\qquad
 G(z,s)=\operatorname{sgn}(s)e^{-kt^2\L}f(z).
\end{equation*}
The one-sided normal derivative of $W$ has a jump of
$-2e^{-kt^2\L}f$ at $s=0$.  Equivalently, for every compactly supported
product-form test function $\varphi$,
\begin{equation}\label{reflected-weak-equation}
 \int_{X\times\mathbb R}
 \left(\partial_sW\,\overline{\partial_s\varphi}
       +\frac{d\Gamma(W,\overline\varphi)}{d\mu}
       +VW\overline\varphi\right)d\mu ds
 =-\int_{X\times\mathbb R}G\,
       \overline{\partial_s\varphi}\,d\mu ds.
\end{equation}
Indeed, $\partial_s\operatorname{sgn}(s)=2\delta_0$ and integration by
parts in the two half-lines gives \eqref{reflected-weak-equation}.
Thus the boundary datum has become a divergence-form forcing term, and
no temporal cutoff of size $t$ is used at the larger spatial scales.

Put $R_j=A^jt$.  Fix a sufficiently large numerical constant $a$ and
set
\[
 D_j=B(y,aR_j)\times(-aR_j,aR_j),\qquad c_j=W_{D_j}.
\]
Also let
\[
 D_j^+=B(y,aA^{1/2}R_j)\times
       (-aA^{1/2}R_j,aA^{1/2}R_j),
 \qquad c_j^+=W_{D_j^+}.
\]
The value of $a$ is fixed so that $B\times I_t\subset D_0$.  These
rectangles are quantitatively comparable with balls in the product
maximum metric.  For each $j$, choose real product Lipschitz cutoffs
$\eta_j$ with $0\le\eta_j\le1$ such that
\[
 \eta_j=1\ \hbox{on }D_j,\qquad
 \operatorname{supp}\eta_j\subset D_j^+,
\]
and
\[
 |\nabla_{x,s}\eta_j|\le C/R_j.
\]
The factor $A$ was chosen so that every fixed weak-Poincar\'e dilation
of $D_j^+$ is contained in $D_{j+1}$.

Write $d\nu=d\mu\,ds$.  We first record the two scalar estimates used in the energy argument.
The Gaussian bound and an annular decomposition give
\begin{equation}\label{reflected-source-estimate}
 \left(\frac1{\nu(D_{j+1})}\int_{D_{j+1}}|G|^2\,d\nu\right)^{1/2}
 \le CA^{j\beta}\mathcal M(|f|^r)(x)^{1/r},
 \qquad \beta=Q(1/r-1/2).
\end{equation}
This is the local $L^r$-to-$L^2$ heat estimate at scale $t$, and the factor
$A^{j\beta}$ is precisely the volume loss between the heat scale $t$
and the product scale $R_j$.  Next,
\begin{equation}\label{reflected-oscillation-estimate}
 \frac1{R_j}
 \left(\frac1{\nu(D_{j+1})}\int_{D_{j+1}}|W-c_{j+1}|^r\,d\nu\right)^{1/r}
 \le C\mathfrak M_r f(x).
\end{equation}
To see this without claiming arbitrary off-diagonal order, write
\begin{align*}
 W(\cdot,s)-h
 &=(e^{-kt^2\L}-I)h
   +e^{-kt^2\L}(\Pp_{|s|}-I)h,\\
 (e^{-kt^2\L}-I)h
 &=t\,\psi_k(t\sqrt\L)f,
 \qquad \psi_k(\lambda)=\frac{e^{-k\lambda^2}-1}{\lambda},\\
 (\Pp_{|s|}-I)h
 &=-\int_0^{|s|}\Pp_vf\,dv.
\end{align*}

More explicitly, for $R\ge t$, $d(x,y)<\kappa t$ and
$B_R=B(y,cR)$, Gaussian annular summation and scalar Poisson
annular summation give, uniformly for $1\le k\le m$ and $v\le cR$,
\[
 \begin{split}
 \operatorname{Av}_r((e^{-kt^2\L}-I)h;B_R)
       &\le Ct\,\mathcal M(|f|^r)(x)^{1/r},\\
 \operatorname{Av}_r(e^{-kt^2\L}(\Pp_v-I)h;B_R)
       &\le Cv\,\mathcal M(|f|^r)(x)^{1/r}.
 \end{split}
\]
For the first inequality use the scalar kernel representation of
$t\psi_k(t\sqrt\L)$; its kernel has size $Ct$ and a summable
annular majorant at scale $t$. This also follows by integrating
the heat kernels in
$(I-e^{-kt^2\L})\L^{-1/2}
=\pi^{-1/2}\int_0^\infty
 [u^{-1/2}-\mathbf1_{\{u>kt^2\}}(u-kt^2)^{-1/2}]
 e^{-u\L}\,du$.
The absolute scalar coefficient has integral $C_k t$.
For the second use
$-\int_0^v e^{-kt^2\L}\Pp_w f\,dw$ and the scalar
Gaussian--Poisson annular bounds. Spatial averaging over $B_R$
controls the small kernel scales, and doubling controls the
larger scales by balls about $x$.
Since $|s|\lesssim R_j$ on $D_{j+1}$, these estimates and
\eqref{Pr0} applied to $h$, with $\mathbf dh=Rf$, prove
\eqref{reflected-oscillation-estimate}.

The identical argument, with $D_j^+$ in place of $D_{j+1}$, gives

\begin{equation}\label{reflected-oscillation-intermediate}
 \frac1{R_j}
 \left(\frac1{\nu(D_j^+)}\int_{D_j^+}|W-c_j^+|^r\,d\nu\right)^{1/r}
 \le C\mathfrak M_r f(x).
\end{equation}

 The ordinary
mean cannot be inserted directly in the Schr\"odinger form, because
$\L(W-c)=\L W-cV$.  Instead use a cutoff $V$-weighted mean.  Let
$DW=(\mathbf dW,\partial_sW)$ and set
\[
 \mathcal E_j^2=
 \frac{1}{\nu(D_j)}\iint_{D_j}|DW|^2\,d\nu.
\]
For the cutoff $\eta_j$ above, define
\begin{equation}\label{weighted-cutoff-mean}
 m_j=\frac{\displaystyle\int\eta_j^2VW\,d\nu}
          {\displaystyle\int\eta_j^2V\,d\nu}.
\end{equation}
The denominator is positive because $V>0$ almost everywhere.  Test
\eqref{reflected-weak-equation} with
$\eta_j^2(W-m_j)$ and take real parts.  By the definition of $m_j$, we have
\[
 \operatorname{Re}\int\eta_j^2VW\overline{(W-m_j)}\,d\nu
   =\int\eta_j^2V|W-m_j|^2\,d\nu\ge0.
\]
Thus the potential term is retained with its correct sign, rather than
being cancelled by a constant test.  Cauchy's inequality gives the
standard inhomogeneous Caccioppoli estimate
\begin{equation}\label{weighted-mean-caccioppoli}
 \mathcal E_j^2\le C\left\{
 \frac{R_j^{-2}}{\nu(D_j^+)}
 \iint_{D_j^+}|W-m_j|^2\,d\nu+
 \frac{1}{\nu(D_j^+)}\iint_{D_j^+}|G|^2\,d\nu\right\}.
\end{equation}
 The reflected jump
at $s=0$ is already represented by $G$ in
\eqref{reflected-weak-equation}, so there is no extra trace term.

It remains to compare $m_j$ with the ordinary mean
$c_j^+=W_{D_j^+}$.  On the product space the weight
$\widetilde V(z,s)=V(z)$ belongs to $RH_{q_0}\cap A_\infty$ with the same
quantitative constants up to the fixed product geometry.  Since
$\eta_j=1$ on $D_j$ and $D_j$ is a fixed proportion of $D_j^+$,
doubling of $\widetilde V\,d\nu$ and the reverse H\"older inequality give,
with $q_0'=q_0/(q_0-1)$,

\begin{align}
 |m_j-c_j^+|
 &\le
 \frac{\int\eta_j^2V|W-c_j^+|\,d\nu}
      {\int\eta_j^2V\,d\nu}\le C\left(\frac1{\nu(D_j^+)}\int_{D_j^+}
          |W-c_j^+|^{q_0'}\,d\nu\right)^{1/q_0'}.
 \label{weighted-ordinary-comparison}
\end{align}

Here $q_0>(Q+1)/2$, and hence
$q_0'<(Q+1)/(Q-1)$.  The product \eqref{P2} Sobolev exponent is
$2^*=2(Q+1)/(Q-1)$, while the derived product \eqref{Pr0} controls the
$L^r$ oscillation in \eqref{reflected-oscillation-intermediate}.  Interpolating
between $L^r$ and $L^{2^*}$ (with the usual arbitrary finite exponent
interpretation in the low-dimensional case) and then using Young's
inequality yields, for $s=2$ and $s=q_0'$ and every $\delta>0$,

\begin{align}
 R_j^{-2}\left(\frac1{\nu(D_j^+)}\int_{D_j^+}
 |W-c_j^+|^s\,d\nu\right)^{2/s}
 \le{}&\delta\mathcal E_{j+1}^2\notag\\
 &+C_\delta R_j^{-2}
 \left(\frac1{\nu(D_j^+)}\int_{D_j^+}|W-c_j^+|^r\,d\nu\right)^{2/r}.
 \label{weighted-mean-interpolation}
\end{align}

If $s\le r$, this follows directly from H\"older's inequality. If  $r<s<2^*$, it is precisely the stated interpolation.  Fixed weak
Poincar\'e dilations of $D_j^+$ are contained in $D_{j+1}$ by the
choice of the scale factor in the cylinders.

Combining \eqref{weighted-ordinary-comparison} and
\eqref{weighted-mean-interpolation} with the triangle inequality shows
\[
 {\frac{R_j^{-2}}{\nu(D_j^+)}\int_{D_j^+}|W-m_j|^2\,d\nu}
 \le \delta\mathcal E_{j+1}^2
 +C_\delta\bigl(\mathfrak M_r f(x)\bigr)^2.
\]

All volume comparisons above are made after fixing $A$:
$\nu(D_{j+1})/\nu(D_j^+)\le C_D A^{(Q+1)/2}$ and
$\nu(D_j^+)/\nu(D_j)\le C_D A^{(Q+1)/2}$.
Their constants, the weight-doubling constants, and the fixed
Sobolev dilation are included in a constant $C_*(A,r)$.
First fix $A$, then choose $r$ by \eqref{Cotlar-r-choice}, and finally
choose the Young parameter so that $C_*(A,r)\delta\le1/2$.
No subsequent enlargement of $A$ is made in this iteration.

Choose $\delta$ in \eqref{weighted-mean-interpolation} sufficiently small
and substitute that estimate into \eqref{weighted-mean-caccioppoli}.
Together with \eqref{reflected-source-estimate} this gives
\begin{equation*}
 \mathcal E_j^2\le\frac12\mathcal E_{j+1}^2
 +C A^{2j\beta}\bigl(\mathfrak M_r f(x)\bigr)^2.
\end{equation*}
The exponent $r$ was chosen close enough to $2$ that
$A^{2\beta}<2$, where $\beta=Q(1/r-1/2)$.  Iterating the preceding
additive inequality through level $N$ gives
\[
 \mathcal E_0^2\le 2^{-N}\mathcal E_N^2
 +C\bigl(\mathfrak M_rf(x)\bigr)^2
 \sum_{j=0}^{N-1}\left(\frac{A^{2\beta}}2\right)^j.
\]
The geometric sum is uniformly bounded.  For spectrally
localized $f$, the global integral
$\int_{\mathbb R}\int_X|DW|^2\,d\mu ds$ is finite by the spectral
theorem.  Hence the extra factor $2^{-j}$ from iteration forces the
outer averaged-energy term to zero.
Consequently
\[
 \mathcal E_0\le C\mathfrak M_r f(x).
\]
As $B\times I_t\subset D_0$ with comparable normalizing measures, this
proves \eqref{low-frequency-regularization-new}.  The forcing term is
exactly the reflected divergence datum $G$, and the potential has been
handled without subtracting an ordinary constant.

Adding \eqref{Cotlar-high-pointwise} and
\eqref{low-frequency-regularization-new} proves
\eqref{Cotlar-local-pointwise}. Taking the supremum over the Whitney
region gives \eqref{Cotlar-Whitney} for spectrally localized $f$.
For general $f\in L^2(X)$, let
$f_n=\mathbf1_{[1/n,n]}(\L)f$. Then $f_n\to f$ and
$Rf_n\to Rf$ in $L^2(X)$.  Since the maximal operator is bounded on
$L^{2/r}(X)$, a subsequence converges almost everywhere on the right
side.  Moreover, for every fixed Whitney cylinder $B\times I_t$,
\[
 (R\Pp_sf_n,-\Pp_sf_n)\longrightarrow
 (R\Pp_sf,-\Pp_sf)
 \quad\hbox{in }L^2(B\times I_t;T^*X\oplus\mathbb C).
\]
This follows from the $L^2$ boundedness of $R$, the contractivity of
$\Pp_s$, and Fubini.  A further subsequence converges almost everywhere on
the cylinder, so Fatou's lemma gives \eqref{Cotlar-Whitney} for $f$.

Finally, since the Hardy--Littlewood maximal operator is bounded on
$L^{2/r}(X)$,   \eqref{Cotlar-Whitney}, the form estimate
$\|Rf\|_2\le\|f\|_2$, and spectral truncation yield
\eqref{R-Poisson-L2}.
\end{proof}

\subsection{Hardy spaces adapted to the Schr\"odinger operator and atoms}\label{sec:Hardy-prelim}

For $0<p\le1$, define the Hardy space $H^p_\L(X)$ adapted to the
Schr\"odinger operator $\L$ as the completion of
\[
 \left\{f\in L^2(X):
 \left\|\left(\int_0^\infty\frac1{\mu(B(x,t))}\int_{B(x,t)}
 |t^2\L e^{-t^2\L}f(y)|^2\,d\mu(y)\frac{dt}{t}\right)^{1/2}
 \right\|_{L^p(X)}<\infty\right\}.
\]
This definition uses the cone of aperture one.  By the doubling property, replacing
$B(x,t)$ by $B(x,at)$ for any fixed $a>0$ gives an equivalent
quasi-norm.  In particular, the fixed aperture $\kappa$ in the Whitney
maximal function \eqref{N2-def} is compatible with this definition.

This is the heat-square-function Hardy space used in
\cite[Theorem~3.12]{DuongLi}.  At $p=1$ it is also equivalent to the
Poisson square-function formulation by \cite[Theorem~4.14]{HLMY}.
For $p<1$ we retain the heat-square-function definition throughout.

\begin{defn}\label{def:operator-atom}
Let $0<p\le1$ and let $M$ be a positive integer.  A function $a$ is a
$(p,2,M)_\L$-atom associated with $B=B(x_B,r_B)$ if
$a=\L^Mb$ for some $b\in\mathscr D(\L^M)$ such that, for
$0\le k\le M$,
\begin{equation*}
 \supp(\L^kb)\subset B,
 \qquad
 \|(r_B^2\L)^kb\|_2
 \le r_B^{2M}\mu(B)^{1/2-1/p}.
\end{equation*}
\end{defn}

\begin{prop}\label{prop:atomic}
Let $0<p\le1$ and
\begin{equation}\label{M-choice}
 2M-1>Q\left(\frac1p-\frac12\right)+2.
\end{equation}
Every $g\in H^p_\L(X)\cap L^2(X)$ has a representation
\begin{equation*}
 g=\sum_j\lambda_ja_j\quad\hbox{in }L^2(X),
 \qquad
 \sum_j|\lambda_j|^p\le C\|g\|_{H^p_\L}^p,
\end{equation*}
where the $a_j$ are $(p,2,M)_\L$-atoms.  Conversely, every such sum belongs
to $H^p_\L(X)$ with the reverse norm estimate.
\end{prop}

\begin{proof}
Since $\L$ is nonnegative and self-adjoint, it has a bounded
$H^\infty$ functional calculus on $L^2(X)$ and satisfies the
Davies--Gaffney estimates.  Moreover, $V>0$ almost everywhere implies
$\ker_{L^2}\L=\{0\}$ by the form identity, so $\L$ is one-to-one and no
null-space quotient occurs.  Hence all operator hypotheses of
\cite[Theorem~3.12]{DuongLi} are satisfied on the present doubling space
of homogeneous type.  That theorem gives the heat-square-function/atomic
equivalence whenever $M>\frac Q2(\frac1p-\frac12)$.  The stronger choice
\eqref{M-choice} is made only to leave room for the finite-order Poisson
off-diagonal estimates used below.
\end{proof}

\begin{rem}\label{rem:Hardy-range}
 The exact summability condition occurs
in \eqref{M-choice}: in the far-annular estimate one chooses
\[
 Q(1/p-1/2)<\delta<2M-1,
\]
and then sums
$2^{-j[\delta-Q(1/p-1/2)]}$; see
\eqref{atom-annular-L2} below.  Because the operator-adapted atomic order
$M$ may be chosen arbitrarily large, this interval is nonempty for every
$0<p\le1$.  We
state Theorem~\ref{thm:Hp} in the full range $0<p\le1$.
\end{rem}

For each fixed $0<p\le1$, fix a positive integer $M_p$
satisfying \eqref{M-choice}, and put $M=M_p$ for the remainder of the
$H^p_\L(X)$ construction.  This convention removes any ambiguity in the
distribution topology.  If a larger admissible atomic order is used, the
resulting completed Poisson extension is the same: the two constructions
agree on $H^p_\L(X)\cap L^2(X)$ and hence, by the uniform estimates below and
density, on all of $H^p_\L(X)$.

Let $\mathscr T_{\L,p}$ be the $\L$-adapted test space, and fix an integer $K_Q>Q/4+1$, which will be used throughout the paper.  Set
\[
 \begin{aligned}
 \mathscr T_{\L,p}:=\biggl\{\phi\in\bigcap_{k=0}^{M+K_Q+1}\mathscr D(\L^k):{}&
 (1+d(\cdot,x_0))^N(I+\L)^k\phi\in L^2(X)\\
 &\text{for all }N\ge0,\ 0\le k\le M+K_Q+1\biggr\}.
 \end{aligned}
\]
Here $x_0\in X$ is fixed.  Its topology is generated by the seminorms
\[
 \phi\longmapsto
 \mathfrak q_N(\phi):=
 \sum_{k=0}^{M+K_Q+1}\bigl\|(1+d(\cdot,x_0))^N
 (I+\L)^k\phi\bigr\|_2,
 \qquad N=0,1,2,\ldots.
\]
We write $\mathscr T_{\L,p}'$ for the continuous dual of $\mathscr T_{\L,p}$.  The extra integer
$K_Q$ is harmless but useful: it turns the weighted $L^2$ seminorms above
into the local $L^\infty$ control needed to pair a test function uniformly
with atoms.  Spectral cutoffs of compactly supported form-domain functions
belong to $\mathscr T_{\L,p}$, and their separating property is proved in
Lemma~\ref{lem:band-tests} below.

\begin{lem}
\label{lem:test-space-embedding}
For $0<p\le1$, finite atomic sums satisfy
\begin{equation}\label{atomic-test-pairing}
 |\langle g,\phi\rangle|
 \le C\left(\sum_j|\lambda_j|^p\right)^{1/p}
 \mathfrak q_N(\phi),
 \qquad g=\sum_j\lambda_ja_j,
\end{equation}
for one integer $N=N(p,Q,M)$ and all
$\phi\in\mathscr T_{\L,p}$.  Consequently the atomic completion
$H_\L^p(X)$ embeds continuously and injectively in
$\mathscr T_{\L,p}'$, and the distribution represented by an atomic sum is
independent of its atomic representation.
\end{lem}

\begin{proof}
We include the details because the trace and normalization below are taken
in this topology.  The Gaussian estimate and the integral representation
of $(I+\L)^{-K_Q}$ imply
\begin{equation}\label{weighted-local-supremum}
 \sup_{x\in X}(1+d(x,x_0))^N
 |(I+\L)^{-K_Q}F(x)|
 \le C_N\|(1+d(\cdot,x_0))^{N+C_Q}F\|_2
\end{equation}
for every $N\ge0$ and one fixed $C_Q>Q/2$.
Indeed, for $0<s\le1$ the $L^2$-to-$L^\infty$ heat estimate costs
$s^{-Q/4}\mu(B(x,1))^{-1/2}$, while doubling property and a ball comparison with
$B(x_0,1)$ give
$\mu(B(x,1))^{-1/2}\lesssim(1+d(x,x_0))^{Q/2}$, and the integral is finite
because $K_Q>Q/4+1$.  The part $s\ge1$ is controlled by the exponential
factor in the resolvent formula.  Splitting $X$ into unit annuli about
$x$, the Gaussian factor transfers the polynomial weight from $x$ to
the integration variable and proves the displayed weighted form.
Applying \eqref{weighted-local-supremum}
to $(I+\L)^{K_Q}\L^k\phi$, $0\le k\le M$, we have
\begin{equation}\label{test-local-supremum}
 \sup_{x\in X}(1+d(x,x_0))^N|\L^k\phi(x)|
 \le C_N\mathfrak q_{N+C_Q}(\phi)
\end{equation}
for every $N\ge0$.

Let $a=\L^Mb$ be an atom associated with
$B=B(x_B,r_B)$.  If $r_B\le1$, self-adjointness and
\eqref{test-local-supremum} give
\begin{align*}
 |\langle a,\phi\rangle|
 &=|\langle b,\L^M\phi\rangle|\\
 &\le r_B^{2M}\mu(B)^{1/2-1/p}
       \|\mathbf1_B\L^M\phi\|_2\\
 &\le C r_B^{2M}\mu(B)^{1-1/p}
       (1+d(x_B,x_0))^{-N}\mathfrak q_{N+C_Q}(\phi).
\end{align*}
Doubling property, applied backwards from a unit ball and then compared with a
unit ball about $x_0$, yields
\[
 \mu(B)\ge c r_B^Q(1+d(x_B,x_0))^{-Q}.
\]
Since $2M>Q(1/p-1)$ by \eqref{M-choice}, the power of $r_B$ is
nonnegative. By choosing $N>Q(1/p-1)$,  it gives a
bound independent of $B$ and $a$.

If $r_B>1$, we have
\[
 |\langle a,\phi\rangle|
 \le\|a\|_2\|\mathbf1_B\phi\|_2
 \le\mu(B)^{1/2-1/p}\|\mathbf1_B\phi\|_2.
\]
When $r_B\ge d(x_B,x_0)/2$, doubling property shows that $\mu(B)$ is bounded below
by a fixed positive constant up to a fixed dilation.  When
$r_B<d(x_B,x_0)/2$, the polynomial weight in $\mathfrak q_N$ gives
$\|\mathbf1_B\phi\|_2\lesssim
(1+d(x_B,x_0))^{-N}\mathfrak q_N(\phi)$, and the lower volume comparison
costs only a fixed polynomial in $d(x_B,x_0)$.  Choosing $N$ larger than
that power again gives
\begin{equation}\label{uniform-atom-test}
 \sup_a|\langle a,\phi\rangle|\le C\mathfrak q_N(\phi).
\end{equation}

Since $p\le1$, $\ell^p\subset\ell^1$ and
$\sum_j|\lambda_j|\le(\sum_j|\lambda_j|^p)^{1/p}$.  Thus
\eqref{uniform-atom-test} proves \eqref{atomic-test-pairing} and gives a
continuous functional for every atomic sum.  Two atomic representations
of the same $L^2$ function give the same functional by $L^2$ pairing, and the
general assertion follows by completion.  The injectivity of this
continuous map is the last assertion of Lemma~\ref{lem:band-tests}. Its
proof uses a smooth dyadic reproducing formula in $H_\L^p$, rather than
the local $L^2$ separation statement alone.
\end{proof}

\begin{lem}[Hardy multiplier convergence]\label{lem:Hardy-multiplier-convergence}
Fix $p$ and $M$ as in \eqref{M-choice}. There is a finite integer $J$
such that the seminorm
\[
 \mathfrak m_J(m)=\max_{0\le k\le J}
       \sup_{\lambda>0}|\lambda^k m^{(k)}(\lambda)|
\]
controls $\|m(\L)\|_{H_\L^p\to H_\L^p}$.
If $\sup_n\mathfrak m_J(m_n)<\infty$ and $m_n(\lambda)\to1$
for every $\lambda>0$, then $m_n(\L)f\to f$ in $H_\L^p$.
The same assertion holds for a continuously indexed family.
\end{lem}
\begin{proof}
We record the atomic estimate and the convergence argument so that
no density of spectral bands is assumed. For an atom supported in $B$,
put $U_0=4B$ and $U_j=2^{j+2}B\setminus2^{j+1}B$. For every
$0<\eta<2M-Q(1/p-1/2)$, the smooth off-diagonal estimate
\eqref{smooth-multiplier-OD}, applied after a dyadic partition of
the spectral variable, gives
\begin{equation}\label{Hardy-multiplier-atom-tail}
 \|S_\L(m(\L)a)\|_{L^2(U_j)}
 \le C_\eta\mathfrak m_J(m)\,
 2^{-j\eta}\mu(2^jB)^{1/2-1/p},\qquad j\ge0.
\end{equation}
Here $J$ is chosen sufficiently large depending on $M,Q,p,\eta$.
For clarity, the scale factors in this estimate are as follows.
Write $a=\L^Mb$ and use the atom bounds both on $a$ and on $b$.
For $t\ge 2^jr_B$, the bound on $b$ in
$t^2\L e^{-t^2\L}m(\L)\L^Mb$ costs $(r_B/t)^{2M}$.
For $t<2^jr_B$, split the spectral variable at $r_B^{-2}$;
use the same cancellation on the lower part and arbitrary smooth
off-diagonal order on the upper part. At a band of scale $\sqrt T$,
the cancellation factor is $\min\{1,(r_B/\sqrt T)^{2M}\}$,
the heat factor is bounded by
$C_N(t^2/T)(1+t^2/T)^{-N}$, and the spatial factor has arbitrary
order in $1+2^jr_B/\sqrt T$ when the cone is separated from $B$.
Sum first in the dyadic $T$ and then integrate in $dt/t$.
This yields any decay order strictly below $2M$ in units of
$\mu(B)^{1/2-1/p}$. Doubling converts it to
\eqref{Hardy-multiplier-atom-tail}; the loss is
$Q(1/p-1/2)$. For $j=0$ use the $L^2$ square-function theorem.
These steps use only finitely many derivatives of the rescaled
multipliers, bounded by $\mathfrak m_J(m)$.

H\"older on $U_j$ and summation of $2^{-jp\eta}$ prove the uniform
Hardy bound on atoms. The atomic norm equivalence extends it from the
$L^2$ core to its completion.
For convergence apply the same tail estimate to $(m_n-1)(\L)a$.
On any fixed finite union of the $U_j$, the $L^2$ square-function
bound and spectral dominated convergence give convergence in $L^p$,
since that set has finite measure. The tails tend to zero uniformly
by \eqref{Hardy-multiplier-atom-tail}. Thus convergence holds for
each atom, then for finite sums, and finally on the completion by
the uniform Hardy bound. This argument is independent of spectral-band
density and of the distributional embedding.
\end{proof}

For later use, set
\[
 \mathscr B_\L:={\operatorname{span}}\left\{\psi(\L)\eta:
 \psi\in C_c^\infty((0,\infty)),\quad
 \eta\in{\mathcal D(\mathscr E)}\cap C_c(X)\right\}.
\]

\begin{lem}\label{lem:band-tests}
The spectral-band space $\mathscr B_\L$ has the following properties.
\begin{enumerate}
\item For every $0<p\le1$,
$\mathscr B_\L\subset\mathscr T_{\L,p}$, and
$\mathscr B_\L\subset L^q(X)$ for every $1\le q\le\infty$.
\item It is invariant under $\Pp_t$ and under $\L^{\alpha}$ for every
$\alpha\in\mathbb R$; on each fixed spectral band these maps are
continuous in all the indicated norms.
\item It separates locally $L^2$ functions having polynomial annular
growth.  More precisely, a function of that class which annihilates
$\mathscr B_\L$ is a global weak $\L$-harmonic function and hence vanishes
by Lemma~\ref{lem:Liouville}.  In particular, $\mathscr B_\L$ separates all
slices occurring in Lemma~\ref{lem:Dirichlet-general}.
\item It also separates the atomic completion: if
$f\in H_\L^p(X)$ represents the zero functional in
$\mathscr T_{\L,p}'$, then $f=0$ in $H_\L^p(X)$.
\end{enumerate}
\end{lem}

\begin{proof}
For $\psi\in C_c^\infty((0,\infty)),
 \eta\in{\mathcal D(\mathscr E)}\cap C_c(X),$ let $\phi=\psi(\L)\eta$.
{Lemma~\ref{lem:smooth-multipliers} supplies the weighted
scalar and gradient estimates.} Smooth functional calculus and the
Davies--Gaffney estimate give, for every $K,N\ge0$, arbitrary-order
annular decay for $(I+\L)^K\phi$.  Factoring this multiplier through one
heat operator and using the Gaussian bound gives the same assertion in
$L^q(X)$, $1\le q\le\infty$.  These estimates prove the first assertion.
Multiplication of $\psi(\lambda)$ by $e^{-t\sqrt\lambda}$ or
$\lambda^\alpha$ preserves smooth compact spectral support, which proves
the second assertion.

 We prove the third assertion without using $L^2$ injectivity to discard a
 possible distributional zero mode. 
 Let
 $\eta\in{\mathcal D(\mathscr E)}\cap C_c(X)$ and $\tau>0$.  Choose smooth
 cutoffs $\chi_n\in C_c^\infty((0,\infty))$ which equal one on
 $[n^{-1},n]$, vanish outside $[(2n)^{-1},2n]$, and have the usual
 scale-invariant derivative bounds.  Put
\[
 \psi_{n,\tau}(\lambda)
 =\chi_n(\lambda)(1-e^{-\tau\lambda}).
\]
 Then, for every $N>0$,
\begin{equation}\label{band-vanishing-approximation}
 \bigl\|(1+d(\cdot,x_0))^N
 [\psi_{n,\tau}(\L)-(I-e^{-\tau\L})]\eta\bigr\|_2
 \longrightarrow0.
\end{equation}
 We give the details that permit the polynomial weight in this limit.
 Set
 \[
  m_{n,\tau}(\lambda)
  =[\chi_n(\lambda)-1](1-e^{-\tau\lambda})
 \]
 and choose a ball $B_0$ containing $\operatorname{supp}\eta$.  Let
 $A_0=4B_0$ and
 $A_j=2^{j+2}B_0\setminus2^{j+1}B_0$ for $j\ge1$.
 The spectral theorem gives
 \begin{equation}\label{band-local-L2-convergence}
  \|m_{n,\tau}(\L)\eta\|_2\longrightarrow0.
 \end{equation}
 We shall combine this local convergence with a tail estimate uniform in
 $n$.  More precisely, for every $K>0$,
 \begin{equation}\label{band-uniform-annular-tail}
  \sup_{n\ge2}\|\mathbf1_{A_j}m_{n,\tau}(\L)\eta\|_2
  \le C_{K,\tau,\eta}2^{-jK},\qquad j\ge1.
 \end{equation}
We make the multiplier estimate used here explicit.  Let
$q\in C_c^\infty((1/4,4))$ and let its derivatives up to a sufficiently
large order be bounded. {Lemma~\ref{lem:smooth-multipliers}} gives, for
every $H>0$, every $T>0$, and every $h$ supported in $B_0$,
\begin{equation}\label{band-dyadic-multiplier}
 \|\mathbf1_{A_j}q(T\L)h\|_2
 \le C_{H,q}
 \left(1+\frac{2^jr_{B_0}}{\sqrt T}\right)^{-H}
 \left(1+\frac{\sqrt T}{\rho_{B_0}}\right)^{-H}\|h\|_2.
\end{equation}
Here $\rho_{B_0}=\sup_{B_0}\rho>0$.  To see the two factors separately,
write $q(T\L)=\widetilde q(T\L)e^{-T\L}$, where
$\widetilde q(\lambda)=e^\lambda q(\lambda)$.  The smooth compactly
supported multiplier $\widetilde q(T\L)$ has arbitrary-order
$2\to2$ off-diagonal decay at scale $\sqrt T$ by Davies--Gaffney, then split
$e^{-T\L}h$ into annuli about $B_0$ and apply
\eqref{rho-heat-kernel}.  Summing the annuli proves
\eqref{band-dyadic-multiplier}, uniformly for bounded families of the
indicated derivative seminorms.

Choose {$\omega\in C_c^\infty((1/2,2))$} with
$\sum_{k\in\mathbb Z}\omega(2^k\lambda)=1$ for $\lambda>0$, and split $m_{n,\tau}$ at $\lambda=n^{-1}$ and $\lambda=n$.

The multiplier is zero on $[n^{-1},n]$. On $\lambda<n^{-1}$,
the partition $\sum_{\ell\in\mathbb Z}\omega(2^\ell n\lambda)=1$
has no nonzero term with $\ell<0$; on $\lambda>n$, the analogous
partition $\sum_{\ell\in\mathbb Z}\omega(2^{-\ell}n^{-1}\lambda)=1$
has the same property. Consequently the two half-sums defined below
satisfy the exact identity
\[
 m_{n,\tau}=m^{\rm low}_{n,\tau}+m^{\rm high}_{n,\tau}.
\]
This includes the cutoff transition intervals.
  The low pieces are
$m_{n,\tau}(\lambda)\omega(T_{\ell,n}\lambda)$ with
$T_{\ell,n}=2^\ell n$, $\ell\ge0$.  Define the low-frequency part of $m_{n,\tau}$ by
\[
m^{\mathrm{low}}_{n,\tau}(\lambda)
 :=\sum_{\ell\ge0}m_{n,\tau}(\lambda)
   \omega(T_{\ell,n}\lambda),
 \qquad T_{\ell,n}=2^\ell n.
\]
Since
\[
1-e^{-\tau\lambda}
 =\tau\lambda\int_0^1e^{-s\tau\lambda}\,ds,
\]
the rescaled derivative seminorms of the $\ell$th summand are bounded
by $C_{J,\tau}T_{\ell,n}^{-1}$.
Thus \eqref{band-dyadic-multiplier} gives, for arbitrary $H>0$,
\begin{equation}\label{band-low-dyadic}
 \|\mathbf1_{A_j}m^{\rm low}_{n,\tau}(\L)\eta\|_2
 \le C_{H,\tau}\sum_{\ell\ge0}T_{\ell,n}^{-1}
 \left(1+\frac{2^jr_{B_0}}{T_{\ell,n}^{1/2}}\right)^{-H}
 \left(1+\frac{T_{\ell,n}^{1/2}}{\rho_{B_0}}\right)^{-H}
 \|\eta\|_2.
\end{equation}
  Split the sum at
$T_{\ell,n}=4^jr_{B_0}^2$.  The first factor controls the part below
that scale, whereas the critical-radius factor controls the remaining
part.  Taking $H$ sufficiently large yields $C_K2^{-jK}$, uniformly in
$n$.

For the high-frequency pieces put $S_{\ell,n}=2^{-\ell}n^{-1}$ and use
$m_{n,\tau}(\lambda)\omega(S_{\ell,n}\lambda)$.  
Their rescaled derivative seminorms are uniformly bounded. Set
\[
 m^{\rm high}_{n,\tau}(\lambda)=\sum_{\ell\ge0}
 m_{n,\tau}(\lambda)\omega(S_{\ell,n}\lambda).
\]
Applying \eqref{band-dyadic-multiplier} to each term gives directly
\begin{equation}\label{band-high-dyadic}
 \|\mathbf1_{A_j}m^{\rm high}_{n,\tau}(\L)\eta\|_2
 \le C_H\sum_{\ell\ge0}
 (1+2^jr_{B_0}/S_{\ell,n}^{1/2})^{-H}\|\eta\|_2.
\end{equation}

The series is bounded by $C_K2^{-jK}$ {after increasing the smooth multiplier derivative order.}  Equations \eqref{band-low-dyadic} and
\eqref{band-high-dyadic} prove \eqref{band-uniform-annular-tail}.

 Fix $N>0$ and choose $K>N+Q+2$.  By doubling property \eqref{eq:doubling} and
 \eqref{band-uniform-annular-tail}, we have
 \[
  \sup_{n\ge2}\sum_{j\ge J}
  \|(1+d(\cdot,x_0))^N\mathbf1_{A_j}
       m_{n,\tau}(\L)\eta\|_2^2
  \le C2^{-2J},
 \]
 after harmlessly changing the constant in the exponent $K$.
 On the finite union $\bigcup_{j<J}A_j$ the polynomial weight is bounded,
 so \eqref{band-local-L2-convergence} applies.  First let $n\to\infty$
 and then $J\to\infty$ to obtain
 \eqref{band-vanishing-approximation}.  

Now, let $F$ be locally $L^2(X)$, have polynomial annular growth, and satisfy
$\langle F,\phi\rangle=0$ for every $\phi\in\mathscr B_\L$.  Since
$\psi_{n,\tau}(\L)\eta\in\mathscr B_\L$, polynomial growth and
\eqref{band-vanishing-approximation} give
\[
 \langle F,(I-e^{-\tau\L})\eta\rangle=0,
 \qquad \tau>0.
\]

Thus $e^{-\tau\L}F=F$ in local distributions. To pass to the
weak equation, let $F_R=\chi_RF$ with compactly supported Lipschitz
cutoffs and consider $U_R(\tau)=e^{-\tau\L}F_R$.
On each $K\times[\alpha,\beta]$, $0<\alpha<\beta$, the Gaussian
bound and polynomial annular growth give local $L^2$ convergence
of $U_R$ to $U=e^{-\tau\L}F$; the tails are bounded by a convergent
series of the form $\sum_j2^{jC}e^{-c4^j/\beta}$.
The parabolic cutoff-energy estimate, applied on a larger cylinder
also to differences, bounds the spatial form energy and the potential
term and permits passage to the local weak heat equation
\[
 \int_\alpha^\beta\bigl[-\langle U,\eta\rangle\zeta'(\tau)
           +\mathscr E_V(U,\eta)\zeta(\tau)\bigr]\,d\tau=0.
\]
Here $\eta$ is a compactly supported form test and
$\zeta\in C_c^\infty((\alpha,\beta))$.
Since $U(\tau)=F$ in local $L^2$, this also puts $F$ in the local
form domain, including the potential energy on compact sets.
Choose $\int\zeta=1$; the derivative term vanishes and
$\mathscr E_V(F,\eta)=0$. No compactly supported operator-domain
core is required.

Lemma~\ref{lem:Liouville} now gives that $F=0$.  

It remains to prove the fourth assertion.  Choose
$\vartheta\in C_c^\infty((1/2,2))$ so that
\[
 \sum_{\nu\in\mathbb Z}\vartheta(2^{-\nu}\lambda)=1,
 \qquad \lambda>0,
\]
and put

$S_N=\sum_{|\nu|\le N}\vartheta(2^{-\nu}\L)$.
The scalar multipliers have uniformly bounded $\mathfrak m_J$
seminorms and tend pointwise to one. Lemma~\ref{lem:Hardy-multiplier-convergence}
therefore gives
\begin{equation}\label{Hardy-dyadic-reproduction}
 \sup_N\|S_N\|_{H_\L^p\to H_\L^p}<\infty,\qquad
 S_Nf\longrightarrow f\quad\hbox{in }H_\L^p.
\end{equation}
In particular, spectral-band density follows from this limit and
density of the $L^2$ core; it has not been used to prove the limit.

For each fixed $\nu \in \mathbb Z$, the same atomic estimate shows that
$\vartheta(2^{-\nu}\L)f$ is locally   $L^2(X)$ with polynomial annular growth,
and its action on compactly supported form-domain vectors is

\begin{equation*}
 \langle\vartheta(2^{-\nu}\L)f,\eta\rangle
 =\langle f,\vartheta(2^{-\nu}\L)\eta\rangle.
\end{equation*}

If $f$ is zero in $\mathscr T_{\L,p}'$, the right side vanishes because
$\vartheta(2^{-\nu}\L)\eta\in\mathscr B_\L$.  Since the dyadic piece is
locally  $L^2$ and compactly supported form-domain vectors are dense in
local $L^2$, every dyadic piece is zero.  Thus $S_Nf=0$ for every $N$, and
\eqref{Hardy-dyadic-reproduction} gives $f=0$ in $H_\L^p$.  This proves
the claimed injectivity of the embedding in
Lemma~\ref{lem:test-space-embedding}.
\end{proof}

\begin{lem}[Poisson construction]
\label{lem:Poisson-construction}
Let $1<p\le2$ and $g\in L^p(X)$.  For every compact set $K\subset X$,
the Bochner integral
\begin{equation}\label{local-Poisson-integral}
 u_g(\cdot,t):=\int_t^\infty\Pp_sg\,ds
\end{equation}
converges in $L^p(K)$ for every $t>0$.  It defines a normalized local
weak solution and
\[
 -\partial_tu_g(\cdot,t)=\Pp_tg
 \longrightarrow g\quad\text{in }L^p(X)
 \quad(t\to0^+).
\]

For $0<p\le1$ and $g\in H_\L^p(X)$, the construction gives a
normalized local weak solution and its boundary convergence is understood in
$\mathscr T_{\L,p}'$.  More precisely, \eqref{local-Poisson-integral} is first
defined on finite atomic sums.  For every $t>0$ and
$\phi\in\mathscr T_{\L,p}$ the uniform estimate
\begin{equation}\label{uniform-atomic-pairing}
 \sup_{a}\left|\left\langle
       \L^{-1/2}\Pp_ta,\phi\right\rangle\right|
 \le C_{t,\phi}<\infty
\end{equation}
holds, where the supremum is over all normalized
$(p,2,M)_\L$-atoms.  Consequently the construction extends, independently
of the chosen atomic representation, to all $g\in H_\L^p(X)$.
In addition, for every $\phi\in\mathscr T_{\L,p}$,
\begin{equation}\label{uniform-atomic-pairing-infinity}
 \sup_{t\ge1}\sup_a|\langle \L^{-1/2}\Pp_ta,\phi\rangle|<\infty,
 \qquad
 \langle \L^{-1/2}\Pp_ta,\phi\rangle\longrightarrow0
 \quad(t\to\infty)
\end{equation}
for each atom $a$.
Moreover, for every compact $K\subset X$ and
$0<t_0<t_1<\infty$,
\begin{equation}\label{uniform-atomic-local-energy}
 \begin{aligned}
 \sup_a\bigl(&\|T_sa\|_{L^2(K\times(t_0,t_1))}
 +\|\partial_sT_sa\|_{L^2(K\times(t_0,t_1))}\\
 &+\|\nabla_xT_sa\|_{L^2(K\times(t_0,t_1))}
 +\|V^{1/2}T_sa\|_{L^2(K\times(t_0,t_1))}\bigr)<\infty,
 \end{aligned}
\end{equation}
where $T_s=\L^{-1/2}\Pp_s$.

\end{lem}

\begin{proof}
Subordination of \eqref{rho-heat-kernel} gives, for every $N>0$,
\begin{equation}\label{rho-Poisson-kernel}
 |\Pp_s(x,y)|
 \le C_N\frac{s}{s+d(x,y)}
 \frac1{\mu(B(x,s+d(x,y)))}
 \left(1+\frac{s+d(x,y)}{\rho(x)}\right)^{-N}.
\end{equation}
Lemma~\ref{lem:rho} implies that $\rho$ is bounded above and below on
each compact set. Integrating \(\eqref{rho-Poisson-kernel}\) in the \(y\)-variable and using an annular decomposition, we obtain
\[
\sup_{x\in K}\int_X|\mathcal P_s(x,y)|\,d\mu(y)
\le C_{K,N}(1+s)^{-N},\qquad s\ge1.
\]   Interpolating
this localized $L^\infty$ estimate with the $L^1$ contractivity of the
submarkovian semigroup yields, after increasing $N$,
\[
 \|\mathbf1_K\Pp_sg\|_p
 \le C_{K,N,p}(1+s)^{-N}\|g\|_p,\qquad s\ge1.
\]
This proves local convergence of \eqref{local-Poisson-integral}.  Strong
continuity of $\Pp_t$ on $L^p$ gives the asserted boundary trace.

We verify separately the local $L^2$ energy regularity, which does not
follow from local $L^p$ convergence when $p<2$.  Fix a compact set
$K\subset X$ and $0<t_0<t_1<\infty$, and choose a compact neighborhood
$K^*$ of $K$.  H\"older's inequality in the $y$ variable in
\eqref{rho-Poisson-kernel}, followed by an annular decomposition, gives,
for every $N>1$,
\begin{equation*}
 \|\mathbf1_{K^*}\Pp_sg\|_2
 \le C_{K^*,t_0,N,p}(1+s)^{-N}\|g\|_p,
 \qquad s\ge t_0/4.
\end{equation*}
Here the constant is finite because $\rho$ is bounded above and below
on $K^*$, and the off-diagonal powers absorb the annular volume losses.
Minkowski's inequality and $-\partial_tu_g=\Pp_tg$ therefore yield
\begin{equation}\label{localized-solution-L2}
 \sup_{t_0/2\le t\le2t_1}
 \bigl(\|u_g(\cdot,t)\|_{L^2(K^*)}
       +\|\partial_tu_g(\cdot,t)\|_{L^2(K^*)}\bigr)
 \le C_{K^*,t_0,t_1,p}\|g\|_p.
\end{equation}
We make the approximation explicit.  First suppose $g\in L^p(X)\cap L^2(X)$
and set
\[
 g_n=(e^{-\L/n}-e^{-n\L})g.
\]
Submarkovian contractivity gives $\|g_n\|_p\le2\|g\|_p$.  Moreover,
$g_n\to g$ in $L^p$: strong continuity handles the first term, while
$e^{-n\L}g\to0$ follows first for $L^1\cap L^2$ by interpolating the
$L^1$ contraction with the $L^2$ spectral convergence (recall that
$\ker\L=\{0\}$), and then for $L^p$ by density.  The multiplier
$(e^{-\lambda/n}-e^{-n\lambda})\lambda^{-1/2}$ is bounded and vanishes
at both spectral endpoints.  Hence $\L^{-1/2}g_n\in L^2(X)$, and the
spectral formula for $u_{g_n}$ is a weak solution.  For arbitrary
$g\in L^p(X)$, first approximate $g$ by elements of $L^p\cap L^2$ and use
the same uniform bounds.  Caccioppoli on a finite covering of
$K\times(t_0,t_1)$, with doubled cylinders contained in
$K^*\times(t_0/2,2t_1)$, gives the uniform estimate
\[
 \|\nabla_{x,t}u_g\|_{L^2(K\times(t_0,t_1))}
 +\|V^{1/2}u_g\|_{L^2(K\times(t_0,t_1))}
 \le C_{K,t_0,t_1,p}\|g\|_p.
\]
Weak compactness, \eqref{localized-solution-L2}, and the already proved
local convergence identify the limit with \eqref{local-Poisson-integral}
and pass the weak equation to the limit.  Thus $u_g$ is a local weak
solution for the full range $1<p\le2$.  The decay in
\eqref{rho-Poisson-kernel} also gives the stated normalization.

For $0<p\le1$, put $T_t=\L^{-1/2}\Pp_t$.  We first record the local
estimate that is needed both for the distributional completion and for
the local weak formulation.  Let $a=\L^Mb$ be associated with
$B=B(x_B,r_B)$.  The expression $T_sa$ is well defined in $L^2(X)$ by
\begin{equation}\label{atom-T-definition}
 T_sa=\L^{M-1/2}\Pp_sb.
\end{equation}
If $r_B\le t_0/4$, the finite-order estimate
\eqref{poisson-OD}, the atom estimate
$\|b\|_2\le r_B^{2M}\mu(B)^{1/2-1/p}$, and annular summation give the
required uniformity as follows.  Let
\[
 \delta_p=2M-Q(1/p-1/2)>0,
 \qquad D_B=d(K,B).
\]
Choose once and for all
\[
 Q(1/p-1/2)+1<N<2M-1,
\]
which is possible by \eqref{M-choice}.  For $s\in[t_0,t_1]$,
write
$T_sa=s^{1-2M}(s^2\L)^{M-1/2}\Pp_sb$ and apply
\eqref{poisson-OD}.  This gives
\begin{equation*}
 \|\mathbf1_KT_sa\|_2
 \le C_{K,t_0,t_1,N}
 r_B^{2M}\mu(B)^{1/2-1/p}
 \left(1+\frac{D_B}{t_0}\right)^{-N}.
\end{equation*}
If $D_B\le2\operatorname{diam}(K)+2$, the lower volume comparison
deduced from doubling bounds the size factor by
$C_{K,t_0}r_B^{\delta_p}$, which is uniform because $r_B\le t_0/4$.
If $D_B$ is larger, the same comparison costs the power
$Q(1/p-1/2)$ of $1+D_B/t_0$, which is absorbed by the chosen $N$.
The estimates
for $\partial_sT_sa=-\Pp_sa$ and for one additional spectral power are
obtained in the same way, using the larger vanishing orders of the
corresponding multipliers.  Caccioppoli on a cylinder enlarged by a fixed factor then
controls $\nabla_xT_sa$ and $V^{1/2}T_sa$. Combining these estimates with the Caccioppoli inequality proves
\eqref{uniform-atomic-local-energy} for all atoms satisfying
$r_B\le t_0/4$, with a constant depending only on
$K,t_0,t_1,p$ and the standing structural constants, and independent
of the atom $a$ and its supporting ball $B$.

Suppose now that $r_B>t_0/4$.  We do not use $L^2$ boundedness of
$\L^{-1/2}\Pp_s$, which would be false at the bottom of the spectrum.
Instead, spectral calculus applied to $a=\L^Mb$ gives, in $L^2$,
\begin{equation}\label{atom-local-integral}
 T_sa=\int_s^\infty\Pp_ra\,dr.
\end{equation}
Indeed, the integral truncated at $R$ differs from \eqref{atom-T-definition}
by $\L^{M-1/2}\Pp_Rb$, whose $L^2$ norm is at most
$C_MR^{1-2M}\|b\|_2$ and therefore tends to zero.  If $K'$ is a fixed
compact enlargement of $K$, \eqref{rho-Poisson-kernel}, the integrated
Poisson off-diagonal estimate, and interpolation with $L^1$ contractivity
give, after increasing $N$,
\begin{equation}\label{large-atom-local-bound}
 \|\mathbf1_{K'}\Pp_r\mathbf1_B\|_{2\to2}
 \le C_{K',N}(1+r)^{-N}
 \left(1+\frac{d(K',B)}r\right)^{-N},
 \qquad r\ge t_0/8.
\end{equation}
Let $K'_{\!*}$ be a fixed compact enlargement of $K'$. When
$B\cap K'_{\!*}\neq\varnothing$, choose a point
$x_B\in B\cap K'_{\!*}$ and compare $B$ with a ball of radius
$t_0/8$ centred at $x_B$.
 Since $r_B>t_0/4$, doubling property \eqref{eq:doubling} and
compactness give $\inf\mu(B)>0$, so
$\|a\|_2\le\mu(B)^{1/2-1/p}$ is uniform.  When $B$ is far from $K'$,
the same ball comparison gives explicitly
\[
 \mu(B)^{1/2-1/p}
 \le C_{K',t_0}
 \left(1+\frac{d(K',B)}{t_0}\right)^{Q(1/p-1/2)}.
\]
This fixed power is absorbed by taking $N>Q(1/p-1/2)+2$ in
\eqref{large-atom-local-bound}.
Integrating \eqref{large-atom-local-bound} in \eqref{atom-local-integral}
therefore gives a bound uniform in the atom.  The same off-diagonal
argument controls $\Pp_sa=-\partial_sT_sa$.  Caccioppoli inequality on a slightly
larger compact cylinder then gives the spatial gradient and potential
terms.  This proves \eqref{uniform-atomic-local-energy}.

We next justify the distributional pairing directly.  For an
atom $a=\L^Mb$, self-adjoint spectral calculus gives
\begin{equation*}
 \langle T_ta,\phi\rangle
 =\langle b,\L^{M-1/2}\Pp_t\phi\rangle,
  \qquad \phi\in\mathscr T_{\L,p}.
\end{equation*}
Let $A_0=B(x_0,2)$ and
$A_j=B(x_0,2^{j+1})\setminus B(x_0,2^j)$ for $j\ge1$.  The preceding
small and large atom arguments, now with $K'=A_j$ and fixed $t>0$,
use only doubling comparisons between $A_j$ and a fixed ball about
$x_0$.  They therefore give, for example with
$A=Q(1/p-1/2)+Q/2+2M+2$, a constant $C_t>0$, independent of the atom,
such that
\begin{equation*}
 \sup_a\|T_ta\|_{L^2(A_j)}\le C_t2^{jA},\qquad j\ge0.
\end{equation*}
Consequently, choosing $N>A+1$ and summing the annuli yields
\begin{align*}
 |\langle T_ta,\phi\rangle|
 &\le\sum_{j\ge0}\|T_ta\|_{L^2(A_j)}\|\phi\|_{L^2(A_j)}\le C_t\sum_{j\ge0}2^{-j(N-A)}
 \bigl\|(1+d(\cdot,x_0))^N\phi\bigr\|_2.
\end{align*}
This proves \eqref{uniform-atomic-pairing}.  The same calculation with
$t\ge1$, using the critical-radius factor in
\eqref{rho-Poisson-kernel}, is uniform in $t$.  For each fixed atom,
\eqref{atom-T-definition} and the spectral theorem give
$T_ta\to0$ in $L^2$ as $t\to\infty$.  Hence
\eqref{uniform-atomic-pairing-infinity} follows.

On the $L^2$ Hardy core, $T_t$ is the spectral operator and hence
has a single, representation-independent definition. The uniform
atomic pairing and local energy estimates, followed by the atomic
norm equivalence in Proposition~\ref{prop:atomic}, make this core
operator continuous in the Hardy quasi-norm with values in each of
the indicated local spaces and in $\mathscr T_{\L,p}'$.
Its continuous extension to the completion is unique. For any atomic
representation the partial sums converge in Hardy quasi-norm; their
images therefore converge to that extension. The inclusion
$\ell^p\subset\ell^1$ verifies absolute convergence in each target
seminorm, but is not the reason for independence of representation.

Estimate
\eqref{uniform-atomic-local-energy} gives convergence in the local energy
space on every compact cylinder, so the weak equations pass to the limit.
The same argument for $\Pp_ta=-\partial_tT_ta$ yields
$-\partial_tT_tg=\Pp_tg$ in $\mathscr T_{\L,p}'$.  We justify the
boundary limit directly in this topology. 
Lemma~\ref{lem:Hardy-multiplier-convergence}, applied to
$m_t(\lambda)=e^{-t\sqrt\lambda}$, gives the uniform bound below:
all $\lambda^km_t^{(k)}(\lambda)$ are bounded uniformly in $t>0$.

\begin{equation}\label{uniform-Poisson-molecules}
 \sup_{0<t\le1}\sup_a\|\Pp_ta\|_{H_\L^p}
 +\sup_a\|a\|_{H_\L^p}\le C,
\end{equation}
where both suprema are over normalized $(p,2,M)_\L$-atoms.  For each
fixed atom, the spectral theorem gives $\Pp_ta\to a$ in $L^2$, and hence
$\langle\Pp_ta-a,\phi\rangle\to0$ for every
$\phi\in\mathscr T_{\L,p}$.  If
$g=\sum_j\lambda_ja_j$ is an atomic representation, then
$\sum_j|\lambda_j|<\infty$.  The continuous embedding
$H_\L^p\hookrightarrow\mathscr T_{\L,p}'$ and
\eqref{uniform-Poisson-molecules} provide a summable bound independent
of $0<t\le1$, so the dominated convergence theorem gives
\[
 \langle\Pp_tg-g,\phi\rangle
 =\sum_j\lambda_j\langle\Pp_ta_j-a_j,\phi\rangle
 \longrightarrow0.
\]
Thus $\Pp_tg\to g$ in $\mathscr T_{\L,p}'$ as $t\to0^+$, which is
exactly the boundary convergence required here.

In addition, $m_t(\lambda)\to1$ for $\lambda>0$.
The convergence part of Lemma~\ref{lem:Hardy-multiplier-convergence}
gives $\|\Pp_tg-g\|_{H_\L^p}\to0$. Its proof uses uniform atomic
square-function tails in addition to $L^2$ spectral convergence.

Finally, \eqref{uniform-atomic-pairing-infinity}, dominated convergence theorem,
and $\sum_j|\lambda_j|<\infty$ give
$\langle T_tg,\phi\rangle\to0$ for every $\phi\in\mathscr T_{\L,p}$.
Thus the completed solution has the asserted trace and is normalized.
\end{proof}

{The weighted multiplier seminorms used below are
controlled by Lemma~\ref{lem:smooth-multipliers}, including its
gradient estimate and finite derivative dependence.}
We also give the Dirichlet representation in the following lemma.
\begin{lem}
\label{lem:Dirichlet-general}
Let $0<p\le2$.  Suppose that $v$ is a local weak solution of
$\partial_{tt}v-\L v=0$ and $\N_2(v)\in L^p(X)$.  Assume either that
$1<p\le2$, $f\in L^p(X)$, and $v(\cdot,t)\to f$ in $L^p(X)$ as
$t\to0^+$, or that $0<p\le1$, $f\in H_\L^p(X)$, and
$v(\cdot,t)\to f$ in $\mathscr T_{\L,p}'$.  Then
\[
 v(\cdot,t)=\Pp_tf,\qquad t>0.
\]
\end{lem}

\begin{proof}

We spell out the cutoff step, since $\N_2(v)\in L^p$ does not by itself
put a slice of $v$ in global $L^2$.  Write $G=\N_2(v)$.  We shall use the
following quantified slice estimate.  Whenever $r\simeq s>0$,
\begin{equation}\label{cutoff-slice-control}
\|v(\cdot,s)\|_{L^2(B(x,r))}
+s\|\partial_sv(\cdot,s)\|_{L^2(B(x,r))}
 \le C\mu(B(x,Cr))^{1/2-1/p}
       \|G\|_{L^p(B(x,Cr))}.
\end{equation}
\begingroup

Here are the details.  Cover $B(x,r)$ by balls
$B_i=B(x_i,\kappa s/16)$ with bounded overlap.  Since $r\simeq s$,
the number of balls is bounded by a constant depending only on the
fixed comparison constants and the doubling data.  Choose nested
product boxes centred at $(x_i,s)$, with the innermost spatial base
$B_i$, so that
\[
 Q_i\Subset Q_i'\Subset Q_i''\Subset Q_i^*
 \Subset B(x_i,\kappa s)\times((1-\kappa)s,(1+\kappa)s).
\]
All spatial radii, temporal lengths, and intervening gaps are fixed
positive multiples of $s$.  In particular, every outer box lies
inside the Whitney box in \eqref{N2-def}.  If
\[
 A_i^2=\frac1{s\mu(B_i)}\iint_{Q_i^*}|v|^2\,d\mu dt,
\]
then doubling and the Whitney geometry give $A_i\le C G(\xi)$ for
almost every $\xi\in B_i$, with a fixed constant $C$.  The essential
supremum causes no difficulty: the strict box containment persists
for nearby centres and heights, whose normalizing volumes are
comparable.  Hence
\endgroup
\begin{equation}\label{common-Whitney-average}
 A_i\le {C}\mu(B_i)^{-1/p}\|G\|_{L^p(CB_i)}.
\end{equation}
For a smaller box $Q_i\Subset Q_i^*$, the one-dimensional Sobolev
inequality and Caccioppoli inequality give
\begin{equation}\label{time-slice-energy}
 \sup_{\tau:\,(\cdot,\tau)\in Q_i}
 \int_{B_i}\bigl(|v(z,\tau)|^2
                 +s^2|\partial_tv(z,\tau)|^2\bigr)\,d\mu(z)
 \le \frac C s\iint_{Q_i^*}|v|^2\,d\mu dt.
\end{equation}
\begingroup

To justify the derivative term, first take Steklov averages in $t$.
Because the coefficients are independent of $t$, the difference
quotients $\Delta_hv$ solve the same equation on smaller boxes.
For the nested boxes chosen above, Caccioppoli first gives
\[
 \iint_{Q_i''}|\partial_tv|^2\lesssim
 s^{-2}\iint_{Q_i^*}|v|^2.
\]
Applying it to $\Delta_hv$ and passing to the limit gives
\[
 \iint_{Q_i'}|\partial_{tt}v|^2\lesssim
 s^{-2}\iint_{Q_i''}|\partial_tv|^2.
\]
The one-dimensional Sobolev inequality for $v$ and $\partial_tv$,
with the innermost box $Q_i$ as target, proves
\eqref{time-slice-energy}.  It also provides representatives of
$v$ and $\partial_tv$ continuous in local $L^2$ for positive time;
we use these representatives throughout the proof.

Combining \eqref{common-Whitney-average} and
\eqref{time-slice-energy} and summing the squares proves
\eqref{cutoff-slice-control}.  Indeed, the covering has uniformly
bounded cardinality, and doubling compares every $\mu(B_i)$ with
$\mu(B(x,Cr))$ because $r\simeq s$.  For $p\le2$ we use
$(\sum_i a_i^2)^{1/2}\le(\sum_i a_i^p)^{1/p}$, followed by bounded
overlap for the integrals of $G^p$.  Thus no embedding of $L^p$
into $L^2$ is invoked.  For the spatial gradient we retain the
space--time Caccioppoli estimate.  Consequently the slices of
$v$ and $\partial_tv$ have polynomially weighted local $L^2$
control, while $\nabla_xv$ is controlled in $L^2$ on compact
space--time cylinders.
\endgroup

\begingroup

All pairings below are taken against smooth spectral-band test functions,
with their spatial decay retained.  Fix $x_0\in X$, put
$w(x)=1+d(x,x_0)$, and, for $K=0,1,\ldots$, use the weighted seminorm
\[
 \mathfrak b_K(\theta)
 :=\sum_{j=0}^2\|w^K\L^{j/2}\theta\|_2
       +\|w^K\nabla_x\theta\|_2,
 \qquad \theta\in\mathscr B_\L.
\]
These seminorms are finite.  Indeed, if
$\theta=\zeta(\L)\eta$, where
$\zeta\in C_c^\infty((0,\infty))$ and
$\eta\in\mathcal D(\mathscr E)\cap C_c(X)$, smooth multiplier estimates
give off-diagonal decay of every order
for $\L^{j/2}\zeta(\L)\eta$.  The gradient version follows from the
gradient off-diagonal and local energy estimates.  For a fixed compact
spectral interval $I\Subset(0,\infty)$ and a fixed compact support for
$\eta$, the constant in each such estimate is controlled by finitely
many derivative seminorms of $\zeta$ and by $\|\eta\|_2$.  Thus the
estimates are uniform for bounded smooth families of these multipliers.

Fix $s,t>0$.  Let $\chi_R$ equal one on $B(x_0,R)$, be supported in
$B(x_0,2R)$, and satisfy $|\nabla\chi_R|\le C/R$, where $R\ge1$.
Write $A_R=B(x_0,2R)\setminus B(x_0,R)$.  For a smooth time-dependent
family $\theta_\tau\in\mathscr B_\L$, $0\le\tau\le t$, the preceding
estimates give, for every integer $K\ge0$,

\begin{equation*}
 \sup_{0\le\tau\le t}
 \bigl(\|\theta_\tau\|_{L^2(A_R)}
       +\|\nabla_x\theta_\tau\|_{L^2(A_R)}\bigr)
 \le (1+R)^{-K}
       \sup_{0\le\tau\le t}\mathfrak b_K(\theta_\tau).
\end{equation*}

We will use families for which the supremum on the right, and the
corresponding seminorms of the time derivatives, are finite.
On the other hand, \eqref{cutoff-slice-control} and Caccioppoli,
applied on an annular covering at scales comparable to the positive
time variable, give an exponent $A_p>0$ such that
\begin{equation}\label{solution-annular-growth}
 \sup_{0\le\tau\le t}
 \|v(\cdot,s+\tau)\|_{L^2(A_R)}
 {}+\left(\int_0^t
 \|\nabla_xv(\cdot,s+\tau)\|_{L^2(A_R)}^2\,d\tau\right)^{1/2}
 \le C_{s,t}(1+R)^{A_p}\|G\|_{L^p(X)}.
\end{equation}
The exponent accounts only for the number of covering balls and the
doubling volume comparisons; it is independent of $R$.  The same slice
bound holds for $\partial_tv$ on a compact positive-time interval,
with its constant depending on that interval.

For a fixed smooth spectral-band test $\theta$, define the scalar
distribution
\[
 \mathcal R_R(\tau;\theta)
 :=\frac{d^2}{d\tau^2}
       \langle\chi_Rv(\cdot,s+\tau),\theta\rangle
       -\langle\chi_Rv(\cdot,s+\tau),\L\theta\rangle.
\]
Testing the weak equation with $\chi_R\theta$ and a compactly
supported time test gives the weak commutator identity
\[
 \mathcal R_R(\tau;\theta)
 =\int_X\overline\theta\,d\Gamma(v,\chi_R)
       -\int_Xv\,d\Gamma(\chi_R,\overline\theta),
 \qquad v=v(\cdot,s+\tau).
\]
All integrals on the right are local form-domain pairings.  The potential
terms cancel.  In particular, for the time-dependent tests above,
Cauchy--Schwarz in time and \eqref{solution-annular-growth} yield
\begin{equation}\label{cutoff-semigroup-defect}
 \int_0^t|\mathcal R_R(\tau;\theta_\tau)|\,d\tau
 \le \frac{C_{s,t}}R(1+R)^{A_p-K}\|G\|_p
       \sup_{0\le\tau\le t}\mathfrak b_K(\theta_\tau)
 \longrightarrow0
 \quad(R\to\infty),
\end{equation}
provided $K>A_p+2$.  The same conclusion holds after multiplication
by a compactly supported scalar time test.  Thus spatial cutoffs may be
removed uniformly for the smooth time-dependent families used below.

We also need control for unbounded positive times.  For each fixed
$s>0$, the slice estimate and doubling give integers $N,B\ge0$ such that
\begin{equation}\label{band-polynomial-growth}
 \begin{aligned}
 &|\langle v(\cdot,s+T),\theta\rangle|
       +|\langle\partial_tv(\cdot,s+T),\theta\rangle|\\
 &\qquad\le C_s(1+T)^B\|G\|_p\,\|w^N\theta\|_2,
 \qquad T\ge0,\quad\theta\in\mathscr B_\L.
 \end{aligned}
\end{equation}
Here the same weighted seminorm controls every test, so the estimate
also applies uniformly to time-dependent tests.  More precisely,
covering $B(x_0,R)$ by balls at scale $s+T$ and using
\eqref{cutoff-slice-control} gives, for some finite $A,B$,
\[
 \|v(\cdot,s+T)\|_{L^2(B(x_0,R))}
 +\|\partial_tv(\cdot,s+T)\|_{L^2(B(x_0,R))}
 \le C_s(1+R)^A(1+T)^B\|G\|_p,\qquad R\ge1.
\]
The factor $(s+T)^{-1}$ in the derivative estimate is bounded by $s^{-1}$.
Choosing an integer $N>A$ and summing over the dyadic annuli about $x_0$
gives the stronger estimate
\begin{equation}\label{weighted-solution-polynomial-growth}
 \|w^{-N}v(\cdot,s+T)\|_2
 +\|w^{-N}\partial_tv(\cdot,s+T)\|_2
 \le C_s(1+T)^B\|G\|_p,\qquad T\ge0,
\end{equation}
which proves \eqref{band-polynomial-growth}.  The constants can be
chosen uniformly when $s$ ranges over a compact subset of $(0,\infty)$.

Now fix $\phi=\zeta(\L)\eta\in\mathscr B_\L$, with
$\operatorname{supp}\zeta\subset[a,b]\Subset(0,\infty)$.
For every integer $N\ge0$, the smooth multiplier estimates give
\begin{equation}\label{weighted-band-Poisson-decay}
 \|w^N\Pp_T\phi\|_2
 +\|w^N\sqrt\L\Pp_T\phi\|_2
 \le C_{N,\phi}(1+T)^m e^{-cT},\qquad T\ge0,
\end{equation}
for some $m\ge0$ and $c>0$.  To make the uniformity explicit, for each
fixed integer $k\ge0$ and $j=0,1,2$,
\[
 \max_{0\le\ell\le k}\sup_{\lambda\in[a,b]}
 \left|\partial_\lambda^\ell
       \bigl(\lambda^{j/2}e^{-T\sqrt\lambda}\zeta(\lambda)\bigr)\right|
 \le C_{k,j,\zeta}(1+T)^k e^{-T\sqrt a}.
\]
Applying the off-diagonal estimates with a sufficiently high finite
derivative order, and then summing the weighted annuli, proves
\eqref{weighted-band-Poisson-decay}.  The same argument with the
gradient estimates gives this decay for
$\mathfrak b_N(\Pp_T\phi)$; inserting further powers of $\sqrt\lambda$
also controls its time derivatives.  In particular, all the families
used in \eqref{cutoff-semigroup-defect} have the required uniform bounds
on compact time intervals.

Define
\[
 H_s(T)=\langle\partial_tv(\cdot,s+T),\Pp_T\phi\rangle
          +\langle v(\cdot,s+T),\sqrt\L\Pp_T\phi\rangle,
 \qquad T\ge0.
\]
The weighted estimates ensure that these pairings are well defined.
For completeness, replace $v$ and $\partial_tv$ in this expression by
$\chi_Rv$ and $\chi_R\partial_tv$ and call the result $H_{s,R}$.
Testing the weak equation with
$\chi_R\Pp_T\phi$ and an additional compactly supported time test gives
\[
 H_{s,R}'(T)=\mathcal R_R(T;\Pp_T\phi)
 \quad\hbox{in the distributional sense}.
\]
Indeed, the first-order cross terms cancel because
$\partial_T\Pp_T=-\sqrt\L\Pp_T$, and the remaining terms are exactly
the weak commutator.  This computation uses only compactly supported
spatial tests in the weak equation.  By
\eqref{cutoff-semigroup-defect} the right side tends to zero on every
compact time interval.  The weighted slice bounds and the rapid decay
of the tests also give $H_{s,R}\to H_s$ uniformly there.  Consequently
$H_s'=0$ as a scalar distribution.

The local time regularity established above, together with the uniform
weighted tail estimates, makes $H_s$ continuous, including at $T=0$.
It is therefore constant.  Equations
\eqref{weighted-solution-polynomial-growth} and
\eqref{weighted-band-Poisson-decay} show that
\[
 |H_s(T)|\le C_{s,N,\phi}(1+T)^{B+m}e^{-cT}\|G\|_p
 \longrightarrow0\qquad(T\to\infty).
\]
Thus the constant is zero, and, for every $s>0$ and
$\phi\in\mathscr B_\L$,
\[
 \langle\partial_tv(\cdot,s),\phi\rangle
       +\langle v(\cdot,s),\sqrt\L\phi\rangle=0.
\]
For fixed $t>0$, apply this identity at time $s+r$ to
$\Pp_{t-r}\phi$ and differentiate
\[
 F(r)=\langle v(\cdot,s+r),\Pp_{t-r}\phi\rangle,
 \qquad 0\le r\le t.
\]
The uniform seminorm bounds justify differentiation, first with spatial
cutoffs and then by their removal.  Since
$\partial_r\Pp_{t-r}=\sqrt\L\Pp_{t-r}$, we obtain $F'(r)=0$ and hence
\[
 \langle v(\cdot,s+t),\phi\rangle
       =\langle v(\cdot,s),\Pp_t\phi\rangle.
\]

We now let $s\to0^+$.  If $1<p\le2$,
Lemma~\ref{lem:band-tests} gives $\phi,\Pp_t\phi\in L^{p'}(X)$,
so the assumed $L^p$ trace applies to the right side.  If $0<p\le1$,
these tests belong to $\mathscr T_{\L,p}$, and the assumed convergence
in $\mathscr T_{\L,p}'$ gives the same limit.  On the left side, local
time continuity handles the integral over a fixed ball.  To pass to
the noncompact test $\phi$, choose $N$ such that
\[
 \sup_{u\in[t/2,2t]}\|w^{-N}v(\cdot,u)\|_2<\infty.
\]
Then
\[
 \sup_{u\in[t/2,2t]}
 |\langle v(\cdot,u),\mathbf1_{X\setminus B(x_0,R)}\phi\rangle|
 \le C_t\|\mathbf1_{X\setminus B(x_0,R)}w^N\phi\|_2
 \longrightarrow0.
\]
First taking $s\to0^+$ on the ball and then $R\to\infty$ therefore gives
\[
 \langle v(\cdot,t),\phi\rangle
       =\langle f,\Pp_t\phi\rangle
       =\langle\Pp_tf,\phi\rangle,
 \qquad\phi\in\mathscr B_\L.
\]
The last equality follows from self-adjointness and density for
$p>1$, and from the atomic construction for $p\le1$.

Finally, both slices belong to the class separated by
Lemma~\ref{lem:band-tests}: they are locally square integrable and have
polynomial annular growth.  For $v(\cdot,t)$ this follows from
\eqref{cutoff-slice-control} and the annular covering above.  For
$\Pp_tf$ with $p>1$, H\"older's inequality in
\eqref{rho-Poisson-kernel} gives
$|\Pp_tf(x)|\le C_t\mu(B(x,t))^{-1/p}\|f\|_p$; volume comparison
with a fixed ball about $x_0$ and doubling then give the required
polynomial local $L^2$ growth.
For $p\le1$, the fixed-positive-time atomic annular estimates used in
Lemma~\ref{lem:Poisson-construction}, together with doubling, give
some finite $D$ such that
\[
 \sup_a\|\Pp_ta\|_{L^2(B(x_0,R))}
       \le C_t(1+R)^D,\qquad R\ge1.
\]
Here the supremum runs over normalized $(p,2,M)_\L$-atoms.  The
constants are polynomial in $R$: the small-atom estimate uses
$\Pp_ta=\L^M\Pp_tb$ and the finite-order off-diagonal bound, while
the large-atom estimate uses the Poisson kernel bound; in both cases
the annular covering and volume comparisons incur only fixed powers
of $1+R$.  For an atomic representation
$f=\sum_j\lambda_ja_j$, the inclusion $\ell^p\subset\ell^1$ yields
\[
 \|\Pp_tf\|_{L^2(B(x_0,R))}
 \le C_t(1+R)^D\sum_j|\lambda_j|<\infty.
\]
This also justifies local $L^2$ convergence of the atomic extension
and its polynomial growth.  Lemma~\ref{lem:band-tests} now gives
$v(\cdot,t)=\Pp_tf$ for every $t>0$, with the locally time-continuous
representative fixed above.
\endgroup

\end{proof}

\section{Proof of the main theorems}\label{sec:proofs}
In this section, we will prove Theorems~\ref{thm:Lp} and \ref{thm:Hp}.  The proof will be
divided into three steps.
\subsection{Step 1: the \texorpdfstring{$L^2$}{L2} Neumann problem}\label{sec:L2}

For $g$ in a compact spectral subspace of $\L$, define
\begin{equation*}
 u_g(\cdot,t)=\Pp_t\L^{-1/2}g.
\end{equation*}
Then
\begin{equation}\label{gradient-formula}
 -\partial_tu_g=\Pp_tg,
 \qquad
 \mathbf d u_g=\mathbf d\L^{-1/2}\Pp_tg.
\end{equation}
Both components of the gradient in \eqref{gradient-formula} extend to
$L^2$ data: the first by contractivity and the second by
\begin{equation*}
 \|\mathbf d\L^{-1/2}f\|_2^2
 \le\|\L^{1/2}\L^{-1/2}f\|_2^2=\|f\|_2^2.
\end{equation*}
Indeed, $V>0$ almost everywhere and
$\langle\L f,f\rangle=\mathscr E(f,f)+\int_X V|f|^2\,d\mu$, so
$\ker_{L^2}\L=\{0\}$.  Consequently,
$\mathbf1_{[1/n,n]}(\L)f\to f$ in $L^2(X)$ for every $f\in L^2(X)$.
Equivalently, the compact spectral subspaces bounded away from zero have
dense union in $L^2(X)$.  This density is what justifies the extension above.

\begin{lem}\label{lem:time-L2}
For $g\in L^2(X)$,
\begin{equation}\label{time-L2}
 \|\N_2(\partial_tu_g)\|_2\le C\|g\|_2.
\end{equation}
Moreover, $-\partial_tu_g(\cdot,t)=\Pp_tg$ converges to $g$ in $L^2$
and non-tangentially almost everywhere.
\end{lem}

\begin{proof}
Let $d(x,y)<\kappa t$, $z\in B(y,\kappa t)$, and
$s\in((1-\kappa)t,(1+\kappa)t)$.  The volume-normalized Poisson kernel
bound and an annular decomposition give
\[
 |\Pp_sg(z)|\le C\mathcal M(|g|)(x).
\]
Taking the Whitney average and the supremum yields
$\N_2(\Pp_tg)(x)\le C\mathcal M(|g|)(x)$.  The $L^2$ boundedness of the
Hardy--Littlewood maximal operator proves \eqref{time-L2}.  The convergence
is the Poisson-semigroup Fatou theorem, obtained from the same maximal
estimate and density.
\end{proof}

The remaining $L^2$ estimate is the first main technical proposition.

\begin{prop}\label{prop:L2-core}
For every $g\in L^2(X)$,
\begin{align}
 \|\N_2(\nabla_xu_g)\|_2&\le C\|g\|_2,
 \label{L2-spatial}
\end{align}
Under the additional hypothesis \eqref{q-weighted}, for each fixed
$0\le\sigma\le1$,
\begin{align}
 \left(\int_0^\infty\int_X
 |V^\sigma\rho^{2\sigma-1}u_g|^2
 \frac{d\mu dt}{\rho}\right)^{1/2}
 &\le C_\sigma\|g\|_2.
 \label{L2-weighted}
\end{align}
\end{prop}

\begin{proof}
By \eqref{gradient-formula},
$\mathbf d u_g(\cdot,t)=R\Pp_tg$. Thus \eqref{L2-spatial} is exactly
\eqref{R-Poisson-L2}.

For the weighted term, define
\[
 A_\sigma f
 :=V^\sigma\rho^{2\sigma-3/2}\L^{-3/4}f.
\]
Lemma~\ref{lem:fractional-critical} says that $A_\sigma$ is bounded on
$L^2$.  Functional calculus then gives
\begin{align*}
 &\int_0^\infty\int_X
 |V^\sigma\rho^{2\sigma-3/2}u_g(x,t)|^2\,d\mu(x)dt\\
 &\qquad=\int_0^\infty
 \|A_\sigma\L^{1/4}\Pp_tg\|_2^2\,dt
 \le C_\sigma\int_0^\infty
 \|\L^{1/4}\Pp_tg\|_2^2\,dt.
\end{align*}
If $E_\lambda$ is the spectral resolution of $\L$, then
\[
 \int_0^\infty\|\L^{1/4}\Pp_tg\|_2^2\,dt
 =\int_{[0,\infty)}\left(\int_0^\infty
 \lambda^{1/2}e^{-2t\sqrt\lambda}\,dt\right)d\|E_\lambda g\|_2^2
 =\frac12\|g\|_2^2.
\]
Since the first line is precisely the square of the left side of
\eqref{L2-weighted}, the proof is complete.
\end{proof}

\begin{lem}\label{lem:L2-Dirichlet}
Let $v$ be a weak solution of
$\partial_{tt}v-\L v=0$ satisfying
\[
 \N_2(v)\in L^2(X)
 \quad\text{and}\quad
 v(\cdot,t)\to f\ \text{in }L^2(X)\ \text{as }t\to0^+.
\]   Then
$v(\cdot,t)=\Pp_tf$ for every $t>0$.
\end{lem}

\begin{proof}
This is the case $p=2$ of Lemma~\ref{lem:Dirichlet-general}. \end{proof}

\begin{prop}\label{prop:representation}
Suppose that $u$ is a local weak solution of
$\partial_{tt}u-\L u=0$,   $\N_2(\nabla_{x,t}u)\in L^2(X)$, and
$-\partial_tu|_{t=0}=g\in L^2(X)$.  Then
\begin{equation*}
 u(\cdot,t)=u_g(\cdot,t)+h
\end{equation*}
almost everywhere, where $h$ is independent of $t$ and $\L h=0$ in the
weak sense. Hence a normalized solution equals $u_g$. The same conclusion
holds without normalization if, in addition, \eqref{q-weighted} holds and
$u\in\mathfrak{N}_{\sigma}^{2}$ for some $0\le\sigma\le1$.
\end{prop}

\begin{proof}
We spell out the difference-quotient step.  Fix a compact product
cylinder $K\times(a,b)\Subset X\times(0,\infty)$ and let
\[
 \delta_hu(x,t)=\frac{u(x,t+h)-u(x,t)}h,
 \qquad |h|<\tfrac12\min\{a,b-a\}.
\]
Subtract the weak formulations for the time translates of $u$ and test
against a compactly supported product-form function in the smaller
cylinder.  Translation commutes with the time derivative, while the
spatial form and multiplication by $V$ are independent of $t$; hence
$\delta_hu$ satisfies the same weak equation there.  Because
$u\in W^{1,2}_{\rm loc}$ in the time variable,
$\delta_hu\to\partial_tu$ in $L^2$ on compact subcylinders.  Applying the
local Caccioppoli estimate to $\delta_hu$ gives bounds for
$\mathbf d\delta_hu$, $\partial_t\delta_hu$, and
$V^{1/2}\delta_hu$ on a still smaller cylinder.  Weak compactness and the
closedness of the product form therefore allow passage to the limit in
the weak equation.  Thus $v=-\partial_tu$ is a local weak solution of the
same equation.  Moreover,
$\N_2(v)\le\N_2(\nabla_{x,t}u)$, and its $L^2$ boundary trace is $g$.
Lemma~\ref{lem:L2-Dirichlet} therefore gives
\[
 -\partial_tu(\cdot,t)=\Pp_tg=-\partial_tu_g(\cdot,t).
\]
Thus $u(\cdot,t)-u_g(\cdot,t)=h$ is independent of $t$.  Substitution in
the weak equation yields $\L h=0$.  The normalization gives $h=0$.

Alternatively, assume \eqref{q-weighted} and
$u\in\mathfrak{N}_{\sigma}^{2}$ for some $0\le\sigma\le1$.
Proposition~\ref{prop:L2-core} gives
$u_g\in\mathfrak{N}_{\sigma}^{2}$ as well.
Therefore the triangle inequality
for the weighted space--time term, applied to $h=u-u_g$, gives
\[
 \int_0^\infty\int_X
 |V^\sigma\rho^{2\sigma-1}h|^2\frac{d\mu dt}{\rho}<\infty.
\]
This step is what rules out a cancellation between $u_g(\cdot,t)$ and
$h$.  Since $h$ is independent of $t$, Tonelli's theorem makes the last
integral infinite unless
$V^\sigma\rho^{2\sigma-1}h=0$ almost everywhere.  When $\sigma=0$ the
coefficient is positive because $0<\rho<\infty$; when $\sigma>0$, the standing $A_\infty$ assumption implies that $V$ is positive
almost everywhere.  Thus $h=0$.
\end{proof}

Now, we are in a position to give the proof of Theorem~\ref{thm:Lp} for $p=2$.
\begin{proof}[Proof of Theorem~\ref{thm:Lp} for $p=2$]
For spectrally localized $g$, the functional calculus gives the equation
$\partial_{tt}u_g-\L u_g=0$.  Formula \eqref{gradient-formula} gives the
Neumann trace.  Lemma~\ref{lem:time-L2} and
Proposition~\ref{prop:L2-core} give
\[
 \|u_g\|_{\mathfrak R^2}\le C\|g\|_2.
\]
Lemma~\ref{lem:Poisson-construction} defines $u_g$ for all
$g\in L^2$.  Proposition~\ref{prop:representation} gives uniqueness.
Under \eqref{q-weighted}, \eqref{L2-weighted} also gives
$\|u_g\|_{\mathfrak{N}_{\sigma}^{2}}\le C_\sigma\|g\|_2$.
\end{proof}

\subsection{Step 2: Hardy data with
\texorpdfstring{$0<p\le1$}{0<p less than or equal to 1}}\label{sec:Hp}

The endpoint proof is reduced to one uniform atomic estimate for the
operator $\L$ itself in the following.

\begin{lem}
\label{lem:atomic-Whitney-offdiagonal}
Let $a=\L^Mb$ be a $(p,2,M)_\L$-atom associated with
$B=B(x_B,r_B)$, and put
\[
 S_j=2^{j+2}B\setminus2^{j+1}B,\qquad j\ge1.
\]
For every $0<\delta<2M-1$,

\begin{equation*}
 \left\|\N_2\bigl(R\Pp_ta,-\Pp_ta\bigr)\right\|_{L^2(S_j)}
 \le C_\delta 2^{-j\delta}\mu(B)^{1/2-1/p}
 \end{equation*}
 with $R=\mathbf d\L^{-1/2}.$
\end{lem}

\begin{proof}

Let $d_j=2^jr_B$ and choose fixed concentric annular enlargements
$S_j\Subset S_j^*\Subset E=S_j^{**}$, with

\begin{equation*}
 d(E,B)\simeq d_j,\qquad
 \{z:d(z,S_j^*)<d_j/8\}\subset E.
\end{equation*}

For example, take $S_j^*=\{3d_j/2<d(x_B,z)<5d_j\}$ and
$E=\{d_j<d(x_B,z)<6d_j\}$.
Fix the dilation $A$ and exponent $r<2$ from
Lemma~\ref{lem:Cotlar-Whitney}, increasing $A$ first if a product
Poincar\'e dilation requires it and then choosing $r$.
Put $\varepsilon=(128A)^{-1}$ and $T_j=d_j/8$. All constants may
depend on these fixed choices, but not on $j$ or the atom.
Define

\begin{align*}
 \mathcal A_j={}&\|\mathbf1_E Ra\|_2
 +\left(\int_0^{T_j}\!\|\mathbf1_E R(\Pp_s-I)a\|_2^2\frac{ds}{s}\right)^{1/2}\\
 &+\left(\int_0^{T_j}\!\|\mathbf1_E s\partial_s(R\Pp_sa)\|_2^2\frac{ds}{s}\right)^{1/2}
 +\left(\int_0^{T_j}\!\|\mathbf1_E\Pp_sa\|_2^2\frac{ds}{s}\right)^{1/2}\\
 &+\left(\int_0^{T_j}\!\|\mathbf1_E s\partial_s\Pp_sa\|_2^2\frac{ds}{s}\right)^{1/2}.
\end{align*}

We will prove the truncated Whitney estimate
\begin{equation}\label{truncated-Whitney-reduction}
 \|\N_{2,<\varepsilon d_j}(R\Pp_sa,-\Pp_sa)\|_{L^2(S_j)}
 \le C\mathcal A_j,
\end{equation}
where the subscript restricts the height $t$ in \eqref{N2-def} to
$0<t<\varepsilon d_j$.

First separate the boundary value before taking any time integral.
On $E$ put
\[
 F(z)=|Ra(z)|+\operatorname*{ess\,sup}_{0<s<T_j}
 |R(\Pp_s-I)a(z)|+\operatorname*{ess\,sup}_{0<s<T_j}|\Pp_sa(z)|.
\]
For a scalar or Hilbert-valued function $H$ on $(0,T)$, applying the
one-dimensional Sobolev inequality to each interval
$(2^{-k-1}T,2^{-k}T)$ in the variable $\log s$ gives

\begin{equation*}
 \operatorname*{ess\,sup}_{0<s<T}|H(s)|^2
 \le C\int_0^T\bigl(|H(s)|^2+|sH'(s)|^2\bigr)\frac{ds}{s}.
\end{equation*}

Indeed, each interval has the same logarithmic length, and the
supremum of its bounds is at most their sum. Apply this inequality
in the scalar or cotangent fibre at almost every $z$, and then use
Tonelli's theorem. The measurable Hilbert-fibre realization of the
separable cotangent module, equivalently its countable measurable
coordinate realization, justifies this fibrewise application.
The spectral time derivatives give the required Sobolev representatives
on every compact time interval. Consequently
\begin{equation}\label{atomic-spatial-envelope}
 \|F\|_{L^2(E)}\le C\mathcal A_j.
\end{equation}
Finiteness follows from the heat estimates below; one may first
apply the argument on finite unions of dyadic time intervals.
In particular, $Ra$ has been counted only once.

Set $W(z,s)=\Pp_{|s|}\L^{-1/2}a(z)$ and
$DW=(\mathbf dW,\partial_sW)$. The reflected equation
\eqref{reflected-weak-equation} has datum
$G(z,s)=\operatorname{sgn}(s)a(z)$, which vanishes on
$E\times\mathbb R$. Fix $x\in S_j$, $d(x,y)<\kappa t$ and
$0<t<\varepsilon d_j$. Let
\[
 D_\ell=B(y,A^\ell t)\times(t-A^\ell t,t+A^\ell t),
 \qquad L=\min\{\ell\ge0:A^\ell t\ge d_j/(64A)\}.
\]
Then $d_j/(64A)\le A^Lt<d_j/64$ and all cylinders, including the
intermediate dilations used for Poincar\'e, lie in
$E\times(-T_j,T_j)$. The initial cylinder contains the Whitney box,
with comparable normalizing measure. The enlarged time interval
is exactly $(t-A^\ell t,t+A^\ell t)$ and can cross zero.
No finite-overlap assertion about these time intervals is needed.

Write $d\nu=d\mu\,ds$ and
$\mathcal E_\ell^2=\nu(D_\ell)^{-1}\iint_{D_\ell}|DW|^2\,d\nu$.
The cutoff weighted-mean argument
\eqref{weighted-cutoff-mean}--\eqref{weighted-mean-interpolation},
with an intermediate cylinder between $D_\ell$ and $D_{\ell+1}$, gives

\begin{equation*}
 \mathcal E_\ell^2\le\tfrac12\mathcal E_{\ell+1}^2
 +C\left(\frac1{\nu(D_{\ell+1})}
       \iint_{D_{\ell+1}}|DW|^r\,d\nu\right)^{2/r},
 \qquad 0\le\ell<L.
\end{equation*}

The source term is zero. Product Poincar\'e is applied on the
intermediate cylinder, whose fixed dilation is contained in
$D_{\ell+1}$; Young's parameter is chosen after $A$ and $r$.
For $s\ne0$ in these cylinders, $|DW(z,s)|\le F(z)$, so their
$L^r$ averages are at most $C\mathcal M_x((\mathbf1_EF)^r)(x)^{1/r}$.
Iteration therefore gives
\begin{equation}\label{atomic-hole-filling-iteration}
 \mathcal E_0^2\le 2^{-L}\mathcal E_L^2
       +C\mathcal M_x((\mathbf1_EF)^r)(x)^{2/r}.
\end{equation}

Retain the finite-time normalization of the terminal term. Define
\[
 K_j(z)=\frac{\mathbf1_E(z)}{d_j}\int_0^{T_j}|DW(z,s)|^2\,ds.
\]
The terminal spatial radius is comparable to $d_j$, with constants
allowed to depend on $A$. Doubling and evenness in $s$ yield
\[
 \mathcal E_L^2\le
 \frac{C}{\mu(B(x,d_j))}\int_{B(x,d_j)}K_j(z)\,d\mu(z).
\]
For every fixed $d>0$ this averaging operator is bounded on $L^1(X)$:
Fubini and doubling give
\[
 \int_X\frac{\mathbf1_{\{d(x,z)<d\}}}{\mu(B(x,d))}\,d\mu(x)\le C
 \quad\hbox{for every }z.
\]
Separating $R\Pp_sa=Ra+R(\Pp_s-I)a$ also gives
\[
 \begin{split}
 \|K_j\|_1\le{}& C\|\mathbf1_E Ra\|_2^2\\
 &+\frac C{d_j}\int_0^{T_j}
 \bigl(\|\mathbf1_E R(\Pp_s-I)a\|_2^2
       +\|\mathbf1_E\Pp_sa\|_2^2\bigr)\,ds
 \le C\mathcal A_j^2.
 \end{split}
\]
The constant boundary term is integrated with $ds/d_j$.
Take the supremum of \eqref{atomic-hole-filling-iteration} over
all initial Whitney boxes. Using $2^{-L}\le1$, the $L^{2/r}$
boundedness of $\mathcal M_x$, and \eqref{atomic-spatial-envelope}
proves \eqref{truncated-Whitney-reduction}.

We now estimate $\mathcal A_j$.  If $E=S_j^{**}$ and
$d=d(E,B)\simeq d_j$, analyticity and
\eqref{heat-gradient-DG} give, for $s>0$,
\begin{align}
 \|\mathbf1_E\L^Me^{-s\L}\mathbf1_B\|_{2\to2}
 &\le C s^{-M}e^{-cd^2/s},\notag\\
 \|\mathbf1_E\mathbf d\L^Me^{-s\L}\mathbf1_B\|_{2\to2}
 &\le C s^{-M-1/2}e^{-cd^2/s}.
 \label{atomic-heat-powers}
\end{align}
The two subordination formulas needed below are
\begin{align*}
 \Pp_ta
 &=\frac{t}{2\sqrt\pi}\int_0^\infty
 s^{-3/2}e^{-t^2/(4s)}\L^Me^{-s\L}b\,ds,
 \\
 R\Pp_ta
 &=\frac1{\sqrt\pi}\int_0^\infty
 s^{-1/2}e^{-t^2/(4s)}\mathbf d\L^Me^{-s\L}b\,ds.
\end{align*}
Using \eqref{atomic-heat-powers}, the atom bound on $b$, and the change of
variables $u=d^2/s$, we obtain, for {$0<t\le d/4$},
\begin{align}
 \|\mathbf1_E Ra\|_2
 &\le C(r_B/d)^{2M}\mu(B)^{1/2-1/p},
 \label{atomic-Ra-decay}\\
 \|\mathbf1_E R(\Pp_t-I)a\|_2
 +\|\mathbf1_E t\partial_t(R\Pp_ta)\|_2
 &\le C(r_B/d)^{2M}(t/d)^2\mu(B)^{1/2-1/p},
 \label{atomic-Riesz-small-decay}\\
 \|\mathbf1_E\Pp_ta\|_2
 +\|\mathbf1_Et\partial_t\Pp_ta\|_2
 &\le C(r_B/d)^{2M}(t/d)\mu(B)^{1/2-1/p}.
 \label{atomic-Poisson-small-decay}
\end{align}
Indeed, \eqref{atomic-Ra-decay} is valid because
$r_B^{2M}\int_0^\infty s^{-M-1}e^{-cd^2/s}\,ds
\lesssim(r_B/d)^{2M}$.  In
\eqref{atomic-Riesz-small-decay} one additionally uses
\[
 |e^{-t^2/(4s)}-1|+t|\partial_te^{-t^2/(4s)}|
 \lesssim \min\{1,t^2/s\}\le t^2/s.
\]
For \eqref{atomic-Poisson-small-decay}, differentiating
$t e^{-t^2/(4s)}$ produces the two factors
$t$ and $t^3/s$, both of which have the stated bound because {$t\le d/4$}.
Squaring \eqref{atomic-Riesz-small-decay}--\eqref{atomic-Poisson-small-decay} and integrating in $dt/t$ gives
\begin{equation}\label{atomic-outer-energy-decay}
 \mathcal A_j\le C2^{-2Mj}\mu(B)^{1/2-1/p}.
\end{equation}
Together with \eqref{truncated-Whitney-reduction}, this proves the desired
estimate for {$0<t<\varepsilon d_j$}.

Finally consider the case {$t\ge\varepsilon d_j$}.  Spectral calculus, the form bound for
$R$, and the same estimates after one logarithmic derivative give
\[
 \|(R\Pp_ta,-\Pp_ta)\|_2
 +\|t\partial_t(R\Pp_ta,-\Pp_ta)\|_2
 \le C(r_B/t)^{2M}\mu(B)^{1/2-1/p}.
\]

Put $a_k=2^k\varepsilon d_j$ and $J_k^+=[a_k,2a_k]$.
For any Hilbert-valued field $H$, any $t\in J_k^+$ and
$d(x,y)<\kappa t$, the corresponding Whitney ball is contained in
$B(x,Ca_k)$, its measure is comparable to $\mu(B(x,a_k))$, and
$I_t\subset[c a_k,Ca_k]$. Therefore
\[
 \N_{2,J_k^+}H(x)^2\le
 \frac{C}{a_k\mu(B(x,a_k))}
 \int_{c a_k}^{C a_k}\int_{B(x,Ca_k)}|H(z,s)|^2\,d\mu(z)\,ds.
\]
Doubling gives
$\int_{B(z,Ca_k)}\mu(B(x,a_k))^{-1}\,d\mu(x)\le C$.
Fubini thus proves the fixed-scale estimate
\begin{equation}\label{Whitney-fixed-scale}
 \|\N_{2,J_k^+}H\|_2^2
 \le C\int_{c a_k}^{C a_k}\|H(\cdot,s)\|_2^2\,\frac{ds}{s}.
\end{equation}
No $L^1$ strong bound for a maximal operator is used.
Apply \eqref{Whitney-fixed-scale} to $H=(R\Pp_sa,-\Pp_sa)$.
The enlarged intervals have bounded overlap; summing their estimates
and the spectral bound above yields
\[
 \|\N_{2,\ge\varepsilon d_j}(R\Pp_sa,-\Pp_sa)\|_2^2
 \le C_\varepsilon(r_B/d_j)^{4M}\mu(B)^{1-2/p}.
\]
Together with \eqref{truncated-Whitney-reduction} and
\eqref{atomic-outer-energy-decay}, this proves the stronger decay
$C2^{-2Mj}\mu(B)^{1/2-1/p}$. The stated range $\delta<2M-1$
is a conservative form sufficient for the subsequent atomic summation;
fixed annular dilations change constants, not the decay exponent.

\end{proof}

\begin{prop}\label{prop:atom-estimate}
Let $0<p\le1$, choose $M$ as in \eqref{M-choice}, and let $a$ be a
$(p,2,M)_\L$-atom.  Set
\begin{equation*}
 u_a(\cdot,t)=\Pp_t\L^{-1/2}a.
\end{equation*}
Then, uniformly in $a$ and its supporting ball,
\begin{equation}\label{atom-estimate}
 \|u_a\|_{\mathfrak R^p}\le C_p.
\end{equation}
\end{prop}

\begin{proof}
Write $B=B(x_B,r_B)$ and
\[
 S_0=4B,
 \qquad S_j=2^{j+2}B\setminus2^{j+1}B\quad(j\ge1).
\]
Put $F_a=\N_2(\nabla_{x,t}u_a)$.  Proposition~\ref{prop:L2-core},
Lemma~\ref{lem:time-L2}, and the atom size give
\begin{equation}\label{atom-near-L2}
 \|F_a\|_{L^2(S_0)}\le C\|a\|_2
 \le C\mu(B)^{1/2-1/p}.
\end{equation}

Choose
\[
 Q(1/p-1/2)<\delta<2M-1,
\]
which is possible by \eqref{M-choice}.  Lemma
\ref{lem:atomic-Whitney-offdiagonal} gives
\begin{equation}\label{atom-annular-L2}
 \|F_a\|_{L^2(S_j)}
 \le C_\delta2^{-j\delta}\mu(B)^{1/2-1/p},
 \qquad j\ge1.
\end{equation}

By H\"older's inequality, doubling property \eqref{eq:doubling}, \eqref{atom-near-L2}, and
\eqref{atom-annular-L2},
\begin{align*}
 \|F_a\|_{L^p(S_j)}
 &\le\mu(S_j)^{1/p-1/2}\|F_a\|_{L^2(S_j)}\le C2^{-j[\delta-Q(1/p-1/2)]},\qquad j\ge1.
\end{align*}
The exponent is positive by the choice of $\delta$.  Summation in $j$,
together with \eqref{atom-near-L2}, proves \eqref{atom-estimate} throughout
the stated range $0<p\le1$.
\end{proof}

Next, we give the proof of Theorem~\ref{thm:Hp}.
\begin{proof}[Proof of Theorem~\ref{thm:Hp}]
First let $g\in H^p_\L(X)\cap L^2(X)$.  By
Proposition~\ref{prop:atomic},
\[
 g=\sum_j\lambda_ja_j\quad\hbox{in }L^2,
 \qquad \sum_j|\lambda_j|^p\lesssim\|g\|_{H^p_\L}^p.
\]
Linearity of the semigroup construction and the $p$-triangle inequality
give
\[
 \|u_g\|_{\mathfrak R^p}^p
 \le C\sum_j|\lambda_j|^p
 \|u_{a_j}\|_{\mathfrak R^p}^p
 \lesssim\|g\|_{H^p_\L}^p,
\]
where Proposition~\ref{prop:atom-estimate} is used in the last step.
The atomic completion in Lemma~\ref{lem:Poisson-construction} gives the
solution for every $g\in H^p_\L(X)$, the Neumann trace in the
operator-adapted distribution topology, and the normalization at
infinity in $\mathscr T_{\L,p}'$.  If $u$ is another normalized solution,
{the local time-difference-quotient proof in
Proposition~\ref{prop:representation} applies for every $p$,
since it uses only local energy regularity. Thus $-\partial_tu$
is a local weak solution.} Apply Lemma~\ref{lem:Dirichlet-general} to
$v=-\partial_tu$.  Then $v=\Pp_tg=-\partial_tu_g$, so
$u-u_g$ is independent of $t$ and weakly $\L$-harmonic.  
To check the separation class, put $h=u-u_g$ and
$F_h=\N_2(\mathbf dh)$, viewing $\mathbf dh$ as a time-independent
field. Then $F_h\in L^p$. Fix a small $r_0>0$. Whitney boxes at
height comparable to $r_0$ give
\[
 \|\mathbf dh\|_{L^2(B(z,r_0))}
 \le C\mu(B(z,Cr_0))^{1/2-1/p}\|F_h\|_p .
\]
Indeed the same smaller spatial ball is contained in the Whitney
boxes for a set of observation points of measure comparable to
$\mu(B(z,r_0))$. Doubling and comparison with a fixed ball give
a polynomial bound in $1+d(z,x_0)$ for the right side.
A fixed-radius covering of $B(x_0,R)$ has polynomially many balls;
summing proves $\|\mathbf dh\|_{L^2(B(x_0,R))}\le C_h(1+R)^B$
for some finite $B$. Poincar\'e on $B(x_0,2^k)$ now bounds the
$L^2$ oscillation by a polynomial in $2^k$.
Comparing the means on successive concentric balls, starting with
the finite mean on $B(x_0,1)$, gives a polynomial bound for their
absolute values as well. Hence $h$ has polynomial local $L^2$
growth. Normalization gives $\langle h,\phi\rangle=0$ on
$\mathscr T_{\L,p}$, and thus on $\mathscr B_\L$.
Lemma~\ref{lem:band-tests} now applies and yields $h=0$.

\end{proof}

\subsection{Step 3: the case \texorpdfstring{$1<p<2$}{1<p<2} by interpolation}\label{sec:interpolation}

Only the case $p=1$ of Theorem~\ref{thm:Hp} is needed for this step.
We nevertheless record the full range \eqref{Hp-range} proved by the
atomic argument.

Let $T^{p,\infty}_2(X)$ denote the Whitney tent space with norm
\[
 \|F\|_{T^{p,\infty}_2}:=\|\N_2F\|_{L^p(X)}.
\]
Huang \cite[Theorem~4.3]{Huang} proves complex interpolation for a broad
scale of Whitney-averaged tent spaces.  His stated separability hypothesis,
however, does not directly cover the present couple, whose outer
non-tangential index is $\infty$ at both endpoints.  We therefore use the
linearization below and interpolate the ambient {Hilbert-valued mixed-norm spaces}
directly.

For fields with a spatial and a vertical component, $\N_2$ is
computed using the pointwise norm in the Hilbert-module direct sum
$T^*X\oplus\mathbb C$.
For $g\in L^2(X)$, define the linear operator, in the $L^2$ spectral
sense,
\[
 \mathbb Sg:=\bigl(R\Pp_tg,-\Pp_tg\bigr),
 \qquad R=\mathbf d\L^{-1/2}.
\]
For spectrally localized $g$ this is the full space--time gradient of
the spectral Poisson extension.
For finite linear combinations of $(1,2,M)_\L$-atoms this is the same
operator, because such combinations belong to $L^2$ and the Poisson
construction agrees with the spectral formula.

 Put
\[
 \mathcal H=L^2(X\times\mathbb R_+;
                   T^*X\oplus\mathbb C)_{(z,s)}.
\]
Equivalently,
$\mathcal H=L^2(\mathbb R_+;L^2(T^*X)\oplus L^2(X))$, with
\[
 \|(\omega,a)\|_{\mathcal H}^2
 =\int_0^\infty\left(
   \|\omega(\cdot,s)\|_{L^2(T^*X)}^2
   +\|a(\cdot,s)\|_{L^2(X)}^2\right)\,ds.
\]
Thus the spatial component is measured in the cotangent module and the
vertical component in the scalar $L^2$ space.

{Put $Y=X\times\mathbb R_+$. For $1\le p\le2$, let $\mathcal X^p$ be the Banach space of
jointly measurable $\mathcal H$-valued fields $G(x;y,t)$ for which}

\begin{equation*}
 \|G\|_{\mathcal X^p}
 =\left\|A_G\right\|_{L^p(X)},\qquad
 A_G(x)=\operatorname*{ess\,sup}_{(y,t)\in X\times\mathbb R_+}
       \|G(x;y,t;\cdot,\cdot)\|_{\mathcal H},
\end{equation*}

is finite. {This measurable mixed-norm space does not require
strong measurability into $L^\infty(Y;\mathcal H)$; all measurability
is imposed jointly in $(x;y,t)$.}
We identify fields that agree almost everywhere
and define
\begin{align*}
 (\mathcal JF)(x;y,t;z,s)
 :={}&\mathbf1_{\{d(x,y)<\kappa t\}}
 \mathbf1_{B(y,\kappa t)}(z)
 \mathbf1_{((1-\kappa)t,(1+\kappa)t)}(s)\times
 \frac{F(z,s)}{[t\mu(B(y,\kappa t))]^{1/2}}.
\end{align*}
The distance, ball indicators, and ball-volume function admit Borel
representatives on the separable doubling space; hence $\mathcal JF$ is
jointly measurable whenever $F$ is.  The map $\mathcal J$ is linear and,
directly from \eqref{N2-def},
\begin{equation}\label{Whitney-linearization}
 \|\mathcal JF\|_{\mathcal X^p}
 =\|F\|_{T^{p,\infty}_2}.
\end{equation}

We prove interpolation in a common space of measurable
$\mathcal H$-valued fields; no lattice operation on cotangent vectors
is used. The Hilbert space $\mathcal H$ is separable: the form domain
is separable in its graph norm, simple one-forms over a countable
measurable generating algebra are dense in the cotangent module,
and the additional time variable preserves separability.
Write $Y=X\times\mathbb R_+$ with product measure. The
$\mathcal X^q$ embed continuously into $L^0(X\times Y;\mathcal H)$
with local convergence in measure. This is a common ambient
space for the compatible Banach couple.

Let $1<p<2$ and $1/p=1-\theta/2$. First take $G$ supported in an
$x$-set of finite measure and with $c\le A_G\le C$ on its support.
After dividing by $\|G\|_{\mathcal X^p}$, assume this norm is one.
The analytic family
\[
 G_z(x;y,t)=G(x;y,t)A_G(x)^{p(1-z/2)-1},\qquad 0\le\Re z\le1,
\]
is set to zero off this support. Boundedness of $\log A_G$
makes it analytic in $\mathcal X^1\cap\mathcal X^2$ in the open strip
and continuous on its closure. It equals $G$ at $z=\theta$, and
\[
 \|G_{i\tau}\|_{\mathcal X^1}=1,\qquad
 \|G_{1+i\tau}\|_{\mathcal X^2}=1.
\]
Multiplication by $e^{\epsilon(z-\theta)^2}$ gives an admissible
family vanishing at vertical infinity; let $\epsilon\downarrow0$.
Thus $\|G\|_{[\mathcal X^1,\mathcal X^2]_\theta}
\le\|G\|_{\mathcal X^p}$ for these fields.

For the reverse inclusion choose a countable dense subset $\{k_n\}$
of the unit ball of $L^1(Y;\mathcal H)$ consisting of simple functions.
With the Hilbert pairing linear in its first argument, set
\[
 T_nG(x)=\int_Y\langle G(x;y,t),k_n(y,t)\rangle_{\mathcal H}\,d\mu(y)dt.
\]
Hilbert-space duality and separability give
$A_G(x)=\sup_n|T_nG(x)|$ almost everywhere. For each finite $N$,
measurably select $n(x)\le N$ attaining the largest modulus for the
field under consideration. With this selection fixed,
$TG(x)=T_{n(x)}G(x)$ is linear and a contraction
$\mathcal X^q\to L^q(X)$ for $q=1,2$.
Scalar $L^q$ interpolation gives
\[
 \|\max_{n\le N}|T_nG|\|_p
 \le\|G\|_{[\mathcal X^1,\mathcal X^2]_\theta}.
\]
Letting $N\to\infty$ proves the reverse embedding.

For general $G\in\mathcal X^p$ use
\[
 G_m=\mathbf1_{B(x_0,m)}(x)
       \mathbf1_{\{1/m\le A_G\le m\}}(x)G.
\]
Dominated convergence gives $G_m\to G$ in $\mathcal X^p$.
Differences of these truncations have the same finite-support and
bounded-amplitude properties. The analytic-family bound makes
$(G_m)$ Cauchy in the interpolation space. Completeness and the
reverse embedding identify its limit with $G$. Hence
\begin{equation}\label{mixed-interpolation}
 [\mathcal X^1,\mathcal X^2]_\theta=\mathcal X^p,
 \qquad\frac1p=1-\frac\theta2.
\end{equation}
Only scalar $L^q$ complex interpolation and the definition of the
complex method from \cite[Chapters~4--5]{BerghLofstrom} are used.

\begin{prop}\label{prop:interpolation}
The $H^1_\L$ estimate in Proposition~\ref{prop:atom-estimate} and the
$L^2$ estimate in Proposition~\ref{prop:L2-core} imply that, for every
$1<p<2$,
\begin{equation}\label{interpolated-gradient}
 \|\mathbb Sg\|_{T^{p,\infty}_2}
 \le C_p\|g\|_{L^p(X)}.
\end{equation}
\end{prop}

\begin{proof}
On finite atomic sums, Proposition~\ref{prop:atom-estimate} gives the
first of the endpoint estimates
\[
 \mathcal J\mathbb S:H^1_\L(X)\longrightarrow\mathcal X^1,
 \qquad
 \mathcal J\mathbb S:L^2(X)\longrightarrow\mathcal X^2.
\]
It therefore extends by density to $H^1_\L(X)$.  The $H^1_\L$ extension
and the spectral $L^2$ operator coincide on
$H^1_\L(X)\cap L^2(X)$, by approximation with finite atomic sums.  Thus
they form a compatible linear operator on the interpolation couple.
We separate the two facts used in the domain interpolation.  First, {apply \cite[Proposition~9.5]{HLMY} with
$p_0=1$, $p_1=2$ and square-function order $\widetilde M=1$.
Its endpoint identifications are $H^1_{\L,1}=H^1_\L$ and
$H^2_{\L,1}=L^2$; the extra order restriction for $p_1>2$ is
irrelevant here.} This gives
\[
 [H^1_\L(X),L^2(X)]_\theta=H^p_\L(X),
 \qquad \frac1p=1-\frac\theta2.
\]
Second, the present Gaussian heat-kernel bound implies
\begin{equation}\label{Hardy-Lp-identification}
 H^p_\L(X)=L^p(X),\qquad1<p<\infty,
\end{equation}
with equivalent norms. {We use the square-function
definition in \cite[Section~9]{HLMY}; the identification with $L^p$
uses the Gaussian bound in addition to the Davies--Gaffney assumptions.}
For clarity, the standard short argument is
as follows.  The Gaussian estimate and annular summation give
\[
 \left\|\left(\int_0^\infty
 \frac{1}{\mu(B(x,t))}\int_{B(x,t)}
 |t^2\L e^{-t^2\L}f(y)|^2\,d\mu(y)\frac{dt}{t}
 \right)^{1/2}\right\|_q
 \le C_q\|f\|_q,
 \qquad 1<q<\infty.
\]
One can first prove this for $q=2$ by the spectral theorem. Then,  the Gaussian
$L^r$--$L^2$ off-diagonal bounds, vector-valued maximal inequality, and
duality give the full range $1<q<\infty$.  Conversely, the Calder\'on reproducing
identity
\[
 f=c\int_0^\infty
 (t^2\L e^{-t^2\L})^2f\,\frac{dt}{t}
 \quad\hbox{in }L^2(X)
\]
and the duality of $T_2^q$ with $T_2^{q'}$ give the reverse inequality
on $L^q(X)\cap L^2(X)$, hence by density on $L^q(X)$.  This proves
\eqref{Hardy-Lp-identification} and therefore
$[H^1_\L(X),L^2(X)]_\theta=L^p(X)$.  Interpolating
the linear map $\mathcal J\mathbb S$ and using
\eqref{mixed-interpolation} and \eqref{Whitney-linearization} proves
\eqref{interpolated-gradient}, first on the dense intersection and then
on all of $L^p(X)$.  If $g\in L^p(X)\cap L^2(X)$, spectral truncation and
Lemma~\ref{lem:Poisson-construction} give, in the local distribution
sense,
\[
 \Pp_t\L^{-1/2}g=\int_t^\infty\Pp_sg\,ds=u_g(\cdot,t),
\]
so the interpolated operator is precisely $\nabla_{x,t}u_g$.  For
general $L^p$ data the same identification follows from
the same lemma and density.
\end{proof}

Now, we continue the proof of Theorem~\ref{thm:Lp} for $1<p<2$.
\begin{proof}[Completion of Theorem~\ref{thm:Lp} for $1<p<2$]
Choose bounded, boundedly supported functions
$g_n\in L^p(X)\cap L^2(X)$ with $g_n\to g$ in $L^p(X)$.  Proposition
\ref{prop:interpolation}, applied to $g_n-g_m$, shows that
$\mathbb S(g_n-g_m)=\nabla_{x,t}(u_{g_n}-u_{g_m})$ and hence
$\nabla_{x,t}u_{g_n}$ is Cauchy in $T^{p,\infty}_2$.  On the other hand,
Lemma~\ref{lem:Poisson-construction} identifies the local distributional
limit with the canonical function
\[
 u_g(\cdot,t)=\int_t^\infty\Pp_sg\,ds.
\]
The weak equation passes to the limit on compact cylinders, and
\eqref{interpolated-gradient} gives
\eqref{Lp-main-estimate}.  The identity
$-\partial_tu_g=\Pp_tg$, strong continuity of the Poisson semigroup on
$L^p(X)$, and Lemma~\ref{lem:Poisson-construction} give the Neumann trace
and normalization.

If $u$ is any other normalized solution,
{the local difference-quotient argument of
Proposition~\ref{prop:representation}, independent of the exponent
$p$, makes $-\partial_tu$ a local weak solution.} Apply
Lemma~\ref{lem:Dirichlet-general} to $v=-\partial_tu$.  Then
$v=\Pp_tg=-\partial_tu_g$, so $u-u_g$ is independent of $t$ and weakly
$\L$-harmonic.  Normalization forces this summand to vanish.
\end{proof}

\noindent{\bf \Large Declarations}

\vspace{1em}

\noindent{\bf Ethical Approval.} Not applicable.

\vspace{1em}
\noindent{\bf Data Availability Statement} We do not analyse or generate any datasets, because our work proceeds within a theoretical and mathematical approach.

\vspace{1em}
\noindent{\bf Competing interests.}
{The author declares no conflict of interest regarding the publication of this article.}

\vspace{1em}
\noindent{\bf {Author's contribution.}} {The author is responsible for all aspects of this work.}

\end{document}